\documentclass[a4paper,11pt,reqno,pdftex]{amsart}

\usepackage{amsmath,amssymb,amsfonts,amsthm}
\usepackage{ifthen}
\usepackage{mathtools}
\mathtoolsset{showonlyrefs,showmanualtags}
\usepackage{latexsym}
\usepackage{mathrsfs}
\usepackage[inline]{enumitem}
\usepackage{tikz,xcolor}

\numberwithin{equation}{section}

\theoremstyle{definition}
\newtheorem{theorem}{Theorem}[section]
\newtheorem{proposition}[theorem]{Proposition}
\newtheorem{lemma}[theorem]{Lemma}
\newtheorem{corollary}[theorem]{Corollary}

\newtheorem{remark}[theorem]{Remark}
\newtheorem{example}[theorem]{Example}

\newcommand{\dlimit}{%
  \stackrel{\mathrm{d}}{\to}%
}%

\newcommand{\plimit}{%
  \stackrel{\mathrm{P}}{\to}%
}%
\newcommand{\floor}[1]{%
  \left\lfloor#1 \right\rfloor%
}

\newcommand{\reals}{%
  \mathbb{R}%
}
\newcommand{\indicator}{%
  \mathbf{1}%
}%
\DeclareMathOperator{\variance}{%
  \mathrm{Var}%
}%
\newcommand{\RiemannLiouville}{%
  \mathrm{RL}%
}%

\title[ERWs and FBMs]{%
  Elephant random walks and fractional Brownian motions}
\author[Y. Nakano]{Yuzaburo Nakano}
\address{Graduate School of Engineering Science, Yokohama National University, Yokohama, Japan}
\email{nakano-yuzaburo-zg@ynu.jp}
\date{}

\begin{document}
\maketitle
\begin{abstract}
  We investigate what class of Gaussian processes appears as the scaling limit of nearest-neighbor elephant random walks (ERWs), and consider the problem of how to obtain a long-range memory Gaussian process as the limiting process.
  We provide a set of sufficient conditions for the scaling limit of nearest-neighbor ERWs to be a Gaussian Volterra process.
  As an application, we show that nearest-neighbor ERWs with an appropriate choice of parameters scale to a fractional Brownian motion and the Riemann--Liouville fractional Brownian motion with Hurst parameter $H>1/2$.
\end{abstract}

\section{Introduction}

\subsection{Previous results on elephant random walks}
\label{sec:IntroPreviousResults}
The elephant random walk (ERW) is a discrete-time stochastic process on the integers with complete memory of its history introduced by Sch{\"u}tz and Trimper \cite{SchutzTrimper04_elephants_can_always_remember_exact_long-range_memory_effects_in_a_non-Markovian_random_walk}. The elephant, starting at the origin, takes a step to the right with probability $q\in [0,1]$ or left with probability $1-q$. Let $\{\beta_{n+1}\}_{n\ge 1}$ be a sequence of independent random variables with $\beta_{n+1}$ having the uniform distribution over $\{1,\dots, n\}$. For $n\ge 1$, the increment $X_{n+1}$ at time $n+1$ is given by
\begin{equation}\label{eq:ERW_step}
  X_{n+1} =
  \begin{dcases*}
    X_{\beta_{n+1}} & with probability $p \in [0,1]$,\\
    -X_{\beta_{n+1}} & with probability $1-p$.
  \end{dcases*}
\end{equation}
We call the sequence $\{\beta_{n+1}\}_{n\ge 1}$ of random variables the \emph{memory variables}, and the parameter $p$ the \emph{memory parameter}.
Then, $S_n = \sum_{k=1}^{n} X_k$ is called the ERW with memory parameter $p$.

Let $\alpha := 2p-1$. Sch{\"u}tz and Trimper \cite{SchutzTrimper04_elephants_can_always_remember_exact_long-range_memory_effects_in_a_non-Markovian_random_walk} showed that there are three distinct regimes for the mean square displacement according to the memory parameter $\alpha$:
\begin{equation}\label{eq:original_ERW_second_moment}
    E[(S_{n})^{2}]\sim 
    \begin{dcases}
        \frac{1}{1-2\alpha}n & \text{if $\alpha <1/2$},\\
        n\log n & \text{if $\alpha =1/2$},\\
        \frac{1}{(2\alpha -1)\Gamma(2\alpha)}n^{2\alpha} &\text{if $\alpha >1/2$}.
    \end{dcases}
\end{equation}
Here, $x_n\sim y_n $ as $n\to \infty$ means that $x_n/y_n$ converges to $1$ as $n$ tends to infinity, and $\Gamma$ is the gamma function.
Based on this result, the ERW is called diffusive if $\alpha<1/2$, and superdiffusive if $\alpha>1/2$.

Some years after their work, many authors \cite{BaurBertoin16_ERW_Polya,Bercu18_martingale_approach_for_ERW,ColettiGavaSchutz17_Central_limit_theorem_and_related_results_for_the_elephant_random_walk,KubotaTakei19_Gaussian_fluctuation_for_superdiffusive_elephant_random_walks,GuerinLaulinRaschel26superdiffusiveERW,Qin25_recurrence_and_transience_of_multidimensional_elephant_random_walks} started to study limit theorems describing the influence of the memory parameter $\alpha$.
We summarize the principal results.
\begin{enumerate}[label = (\roman*), ref= \roman*]
    \item\label{item:ERW_diffusive} If $\alpha<1/2$, then $\displaystyle \frac{S_{n}}{\sqrt{n}} \dlimit N\!\left(0,\frac{1}{1-2\alpha}\right)$, and
    \begin{equation}
        \limsup_{n\to \infty}\pm\frac{S_{n}}{\sqrt{2n\log\log n}}=\frac{1}{\sqrt{1-2\alpha}} \quad \text{almost surely (a.s.)}\label{eq:deffisive_LIL}
    \end{equation}
    Here $\dlimit$ denotes convergence in distribution and $N(m,{\sigma}^{2})$ is a random variable having the normal distribution with mean $m$ and variance ${\sigma}^{2}$.
    \item\label{item:ERW_critical} If $\alpha =1/2$, then
    \begin{gather}
        \frac{S_{n}}{\sqrt{n\log n}}\dlimit N(0,1),\ \text{and}\ \limsup_{n\to\infty} \pm\frac{S_{n}}{\sqrt{2n\log n\log\log\log n}} =1 \quad \text{a.s.}\label{eq:critical_LIL}
    \end{gather}
    \item\label{item:ERW_superdiffusive} If $\alpha >1/2$, then
    \begin{align}
        \lim_{n\to\infty} \frac{S_{n}}{n^{\alpha}} = L_{\alpha} \quad \text{a.s. and in $L^{2}$}\label{eq:superdiffusive_almost_sure_convergence}
    \end{align}
    with $P(L_{\alpha}\neq 0)=1$. In addition, if $1/2<\alpha<1$, then
    \begin{equation}
        \frac{S_{n}-L_{\alpha} n^{\alpha}}{\sqrt{n}} \dlimit N\!\left(0,\frac{1}{2\alpha -1}\right)\!,\ \text{and}\ \limsup_{n\to\infty} \pm\frac{S_{n}-L_{\alpha} n^{\alpha}}{\sqrt{2n\log\log n}}=\frac{1}{\sqrt{2\alpha-1}} ~\text{a.s.}\label{eq:superdiffusive_LIL}
    \end{equation}
\end{enumerate}

In the diffusive regime $\alpha < 1/2$, Baur and Bertoin \cite{BaurBertoin16_ERW_Polya} showed that the scaling limit of the ERW is the continuous Gaussian process
  \begin{equation}
    \int_{0}^{t} \left(\frac{t}{s}\right)^{\alpha} dB(s),
  \end{equation}
  known as the noise-reinforced Brownian motion.
  When $\alpha > 0$, this process is positively reinforced, while it exhibits negative reinforcement when $\alpha < 0$.
  It arises as a universal scaling limit for a large class of positively and negatively step-reinforced random walks \cite{BertenghiRosales-Ortiz22PositivelyNegativelyReinforcedRW,Bertoin21UniversalityNRBM}.
  The noise-reinforced Brownian motion has positively or negatively correlated increments, but retains diffusive scaling.
  In the superdiffusive regime $\alpha > 1/2$, the scaling limit of the ERW is $\{L_{\alpha} t^{\alpha} \colon t\in [0,1]\}$, which is a non-Gaussian process.

  Gut and Stadm{\"u}ller \cite{GutStadmuller21_Variations_of_the_ERW} proved analogous results when the elephant has only a restricted memory, e.g., remembering the most remote step(s), the most recent step(s), or others.
  Laulin \cite{Laulin22IntroduceingSmoothAmnesia} introduced the amnesic ERW, and showed that it exhibits a phase transition from the diffusive regime to the superdiffusive regime.
  For more information on variations of the ERW with generalized memory variables, we refer the reader to Roy, Takei and Tanemura \cite{RoyTakeiTanemura26ERWvaryingmemory}, and references therein.

  In this paper, we investigate what class of Gaussian processes appears as the scaling limit of the nearest-neighbor ERWs.
  We also consider the problem of how to obtain a superdiffusive Gaussian process, such as a fractional Brownian motion, as the limiting process.
\subsection{Fractional Brownian motions}
\label{sec:IntroFBM}
The fractional Brownian motion (FBM) $Z^{H}=\{Z^{H} (t)\colon t\ge 0\}$ with Hurst parameter $H\in (0, 1)$, which was first considered (implicitly) by Kolmogorov \cite{Kolmogorov1940WienerscheSU}, is a continuous centered Gaussian process with covariance kernel
\begin{center}
  $\displaystyle E[Z^{H}(s)Z^{H}(t)] = \frac{1}{2}\left( t^{2H} + s^{2H} - |t-s|^{2H}\right)$\quad for $s, t\ge 0$.
\end{center}
Up to a multiplicative constant, the FBM is the unique centered Gaussian $H$-self-similar process with stationary increments, in law.
The process $Z^{1/2}$ is nothing but a standard Brownian motion.
If $H > 1/2$, then the increments are positively correlated, while they have negative correlation if $H < 1/2$.
The process $Z^{H}$ for $H > 1/2$ exhibits long-range dependence, and is widely used in modeling phenomena in economics, finance, or physics with long-term memory.

Mandelbrot and van Ness \cite{MandelbrotVanNess68FBM} introduced a representation of the FBM as the following Wiener integral:
\begin{align}
  Z^{H} (t)
  &=
  c_{H} \int_{0}^{t} (t-s)^{H-1/2} dB(s)\\
  &\quad +
  c_{H} \int_{-\infty}^{0}\bigl[ (t-s)^{H-1/2} - (-s)^{H-1/2} \bigr] dB(s)\label{eq:MVFBM_representation}
\end{align}
with the normalizing constant
\begin{equation}
  c_{H}
  :=
  \sqrt{\frac{2H\Gamma(3/2-H)}{\Gamma(H+1/2)\Gamma(2-2H)}},\label{eq:FBM_normalizing_constant}
\end{equation}
where $\{B(t) \colon t\in \reals\}$ is a two-sided Brownian motion.
L{\'e}vy \cite{Levy53RandomFunctions}, and Mandelbrot and van Ness \cite{MandelbrotVanNess68FBM} mentioned a related self-similar Gaussian process defined by the Riemann--Liouville fractional integral, which we write
\begin{equation}
  Z_{\RiemannLiouville}^{H} (t)
  :=
  (2H)^{1/2} \int_{0}^{t} (t - s)^{H - 1/2}dB(s).\label{eq:RL-FBM}
\end{equation}
The constant $(2H)^{1/2}$ is chosen so that $E[Z_{\RiemannLiouville}^{H} (1)^{2}] = 1$.
The process $Z_{\RiemannLiouville}^{H}$ is called the Riemann--Liouville FBM.
In other words, the Riemann--Liouville FBM is the process obtained by omitting the second term in \eqref{eq:MVFBM_representation} and adjusting the normalizing constant appropriately.
It is a continuous centered Gaussian $H$-self-similar process, but does not have stationary increments when $H\neq 1/2$ because the time origin in the Riemann--Liouville FBM plays a special role.
However, in the long run, the increments of $Z_{\RiemannLiouville}^{H}$ behave similarly to those of the FBM (see e.g., \cite{LimSithi95AsymptoticRL-FBM}).
In some papers (e.g., \cite{DavidsonHashimzade09TypeITypeIIFBM, MarinucciRobinson99AlternativeFBM}), the FBM and the Riemann--Liouville FBM are referred to as the type I FBM and the type II FBM, respectively.
We refer to Pipiras and Taqqu \cite{PipirasTaqqu17Long-rangeDependenceandSelf-similarity} for more information about long-range memory and self-similar processes.

\subsection{The simplest case of our elephant random walk model and its Volterra-type representation}
\label{sec:IntroModelDescription}
We introduce a nearest-neighbor ERW in which the distribution of the memory variables is provided by a triangular array of deterministic reals.
For simplicity, we give an informal description of our ERW $\{S_{n}\}_{n\ge 0}$ on the integers \emph{without drift terms}, which means $\varepsilon_{n} \equiv 0$ for all $n\ge 1$ in the formal definition in Section \ref{sec:model_definition} below.
Let $\{\mu_{n, k}\colon 1\le k\le n\}$ be a probability distribution on $\{1,\dots, n\}$, and $\{p_{n}\}_{n\ge 1}$ be a sequence of real numbers lying in $[0,1]$.
Independent samples $\beta_{n+1}$ of the memory variables have the distribution $\{\mu_{n, k} \colon 1\le k\le n\}$.
The sequence $\{X_{n}\}_{n\ge 1}$ of increments is such that, given $\{X_{k} \colon k\le n\}$, $X_{n+1}$ is equal to $X_{\beta_{n+1}}$ with probability $p_{n}$, and to $-X_{\beta_{n+1}}$ with probability $1-p_{n}$.
Then, the walk is defined by adding up the increments up to some integer.
We refer to the sequence $\{p_{n}\}_{n\ge 1}$ as the memory parameters, which allows us to think of the walk as having time-dependent memory.
Thanks to the flexibility in choosing the distribution $\{\mu_{n, k}\colon 1\le k\le n\}$ and the memory parameters $\{p_{n}\}_{n\ge 1}$, our model includes a large class of previously studied nearest-neighbor elephant random walks, see Examples \ref{ex:DERW}--\ref{ex:ERWRestrictedMemory} in Section \ref{sec:model_definition}.

We make use of the fact that the position of our ERW described above is represented as a discrete-time stochastic integral
\begin{equation}
  S_{n}
  =
  c_{n, 1} X_{1} + \sum_{j=2}^{n} c_{n, j} d_{j},\label{eq:S_n_representation_without_drift}
\end{equation}
of Volterra-type with respect to the innovation sequence $d_{j} = X_{j} - E[X_{j}\mid X_{1},\dots, X_{j-1}]$.
Conceptually speaking, this form is a discrete-time analogue of Gaussian Volterra processes.
Writing
\begin{equation}
  \frac{S_{\floor{nt}} - c_{\floor{nt}, 1} X_{1}}{r_{n}} = \sum_{j=2}^{\floor{nt}} \frac{\sqrt{n}}{r_{n}}c_{\floor{nt}, j} \cdot \frac{d_{j}}{\sqrt{n}}
\end{equation}
for a normalizing sequence $\{r_{n}\}_{n\ge 1}$, we can regard $d_{j}/\sqrt{n}$ as a discrete-time white noise, and $\frac{\sqrt{n}}{r_{n}}c_{\floor{nt}, j}$ as a discrete integrand of Volterra-type.
One of our results says that under some condition, the scaling limit of our ERW is a Gaussian Volterra process $t\mapsto \int_{0}^{t} K(t, s) dB(s)$, where the integrand $K(t, s)$ is a pointwise limit of the discrete integrand of Volterra-type:
\begin{equation}
  \frac{\sqrt{n}}{r_{n}}c_{\floor{nt}, \floor{ns}} \to K(t, s) \quad \text{as $n\to \infty$.}
\end{equation}
The limiting process has an explicit form of a Wiener integral, and the kernel can be computed in an elementary and unified way.

\subsection{Scaling limit to fractional Brownian motions}
\label{sec:IntroScalestoFBM}
The FBM is one of the most important examples of Gaussian Volterra processes.
They may exhibit non-Markovian behavior and their paths have various degrees of regularity.
Enriquez \cite{Enriquez04AsimpleconstructionofFBM} constructed an FBM via an average of a mixture of correlated random walks.
Sottinen \cite{Sottinen} constructed a disturbed random walk that scales to an FBM by using a Volterra-type kernel of the FBM,
and Nieminen \cite{Nieminen04FBMandMD} and Parczewski \cite{Parczewski14fractionalDonsker} extended this result.
Lindstr{\o}m \cite{Lindstorm07RandomwalkApproximationFBM} showed an FBM can be constructed by using a simple random walk with weights.

For previously studied nearest-neighbor ERWs, the FBM does not appear as the scaling limit of them even if they are in the superdiffusive regime.
Theorems \ref{thm:fractionalFCLT} and \ref{thm:RLfractionalFCLT} in this paper show that our ERW with an appropriate choice of parameters can scale to the FBM and the Riemann--Liouville FBM with Hurst parameter $H > 1/2$.
The distribution $\{\mu_{n, k} \colon 1\le k\le n\}$ is informally described as
\begin{equation}
  \mu_{n, k} \varpropto (n+1-k)^{-\gamma-1}\cdot \left(\frac{k}{n}\right)^{-\gamma}\label{eq:FERWInformalMemoryVariable}
\end{equation}
for some $\gamma \in (0, 1/2)$.
If we choose the memory parameters so that $1-p_{n} \varpropto n^{-\gamma}$ as $n$ tends to infinity, then the process
\begin{equation}
  \left\{\frac{S_{\floor{nt}}}{\sqrt{\variance(S_n)}} \colon t\in [0,1]\right\}
\end{equation}
converges in distribution to a standard FBM with Hurst parameter $\gamma+1/2$.
In this setting, the elephant recalls the recent past steps with high probability, while the distant past can also have a strong influence due to a heavy tail of the memory variable:
\begin{equation}
  P(n-\beta_{n} \ge m) \varpropto m^{-\gamma}.
\end{equation}
This memory mechanism yields an FBM.

Hammond and Sheffield \cite{HammondSheffield13PowerLawPolyaUrnFBM}, and Durieu and Wang \cite{DurieuWang16InfiniteUrnSchemesSSProcess} constructed nearest-neighbor correlated random walks that scale to an FBM with $H>1/2$ and $H<1/2$, respectively.
In particular, a random walk introduced in \cite{HammondSheffield13PowerLawPolyaUrnFBM} has a similarity to our model in the above setting.
Let $k_{n} := n-\beta_{n}$.
Given $\{X_{k}\colon k \le n\}$, the increment $X_{n+1}$ equals $X_{n+1-k_{n+1}}$ with probability $p_{n}$, and equals $-X_{n+1-k_{n+1}}$ with probability $1-p_{n}$.
The procedure of determining the value $X_{n}$ looks similar to the power law P{\'o}lya's urn process considered in \cite{HammondSheffield13PowerLawPolyaUrnFBM}, but a difference is that we only use one-sided increments $\{X_{n}\}_{n\ge 1}$.

\section{Nearest-neighbor elephant random walk model}\label{sec:model_definition}
We give a mathematical definition of our model.
Let $\{\mu_{n, k}\colon 1\le k\le n\}$ be a triangular array of deterministic nonnegative reals, and let $\{\alpha_{n}\}_{n\ge 1}$ and $\{\varepsilon_{n}\}_{n\ge 1}$ be deterministic $[-1, 1]$-valued sequences.
We assume that
\begin{equation}
  \sum_{k=1}^{n} \mu_{n, k} = 1,\quad \text{and} \quad |\alpha_{n}| + |(1-\alpha_{n})\varepsilon_{n}| \le 1.\label{eq:transition_probability_assumption}
\end{equation}
We define a sequence $\{X_{n}\}_{n\ge 1}$ of $\{+1, -1\}$-valued random variables on a probability space $(\Omega, \mathcal{F}, P)$ as
\begin{equation}
  P(X_{1} = +1) = q\in [0,1],\quad P(X_{1} = -1) = 1-q,
\end{equation}
and
\begin{equation}
  P(X_{n+1}=\pm 1 \mid X_1,\dots,X_n)
  =
  \alpha_{n}\sum_{k=1}^{n} \mu_{n, k} \indicator\{X_k = \pm 1\}
  +
  (1-\alpha_{n})\frac{1\pm \varepsilon_{n}}{2}\label{eq:TransitionProb}
\end{equation}
for each $n\ge 1$.
The walk $\{S_n\}_{n\ge 0}$ on the integers is defined by
\begin{equation}
  S_0 := 0,\quad S_n := \sum_{k=1}^{n} X_k.\label{eq:definition_ERW}
\end{equation}
Here, we call $\{\mu_{n, k}\colon 1\le k\le n\}$ the \emph{memory array}, $\{\alpha_{n}\}_{n\ge 1}$ the \emph{memory parameters}, and $\{\varepsilon_{n}\}_{n\ge 1}$ the \emph{drift parameters}.
Note that the assumption \eqref{eq:transition_probability_assumption} ensures that the transition probabilities are well-defined for all $n\ge 1$. Throughout the rest of the present paper, we always assume that \eqref{eq:transition_probability_assumption} holds.

Our model can be considered as a biased ERW with time-dependent memory parameters in which the probability distribution of the memory variables is given by a triangular array of deterministic reals.
If $\alpha_{n} \in [0,1]$ for all $n\ge 1$, there is an elegant interpretation of the transition probability (see \cite{KubotaTakei19_Gaussian_fluctuation_for_superdiffusive_elephant_random_walks}): At each time $n+1$,
\begin{itemize}
  \item with probability $\alpha_{n}$, the walker repeats one of the previous steps selected according to the probability distribution $\{\mu_{n, k}\colon 1\le k\le n\}$; and
  \item with probability $1-\alpha_{n}$, the walker behaves as the simple (asymmetric) random walk.
\end{itemize}
For negative $\alpha_{n}$, the walker moves in the opposite direction to a selected past step with probability $|\alpha_{n}|$, and performs a simple random walk step with probability $1-|\alpha_{n}|$.

The model presented in Section \ref{sec:IntroModelDescription} corresponds to the case where $\alpha_{n} = 2p_{n} - 1$ and $\varepsilon_{n} = 0$ for all $n\ge 1$.

The flexibility in choosing the memory array, the memory parameters, and the drift parameters allows our model to cover several variants of the ERW:
\begin{example}[The dynamic elephant random walk]
  \label{ex:DERW}
  Let $\{\alpha_{n}'\}_{n\ge 1}$ and $\{\beta_{n}'\}_{n\ge 1}$ be $[0,1]$-valued sequences, and $p', q'$ be real numbers lying in $[0,1]$.
  Setting the memory array as $\mu_{n, k} = 1/n$, and the memory parameters and the drift parameters as $q = \alpha_{1}' q' + (1-\alpha_{1}')\beta_{1}'$,
  \begin{equation}
    \alpha_{n}
    =
    \alpha_{n+1}' (2p'-1)\quad \text{and}\quad
    (1-\alpha_{n})\varepsilon_{n}
    =
    (1-\alpha_{n+1}')(2\beta_{n+1}'-1),
  \end{equation}
  we find that our model coincides with the dynamic ERW \cite{ColletideLimaGavaLuiz20DynamicERW, TokumitsuYano25DynamicERW,Tokumitsu26FCLTforDynamicERW}.
  We recall an interpretation of the transition probability: By \eqref{eq:TransitionProb}, the transition probability is represented as
  \begin{equation}
    P(X_{n+1}= + 1 \mid X_1,\dots,X_n)
    =
    \alpha_{n+1}'\left( \frac{1}{2} + (2p'-1)\frac{S_{n}}{2n}\right)
    +
    (1-\alpha_{n+1}')\beta_{n+1}',
  \end{equation}
  which means that at time $n+1$, with probability $\alpha_{n+1}'$, the walker behaves as the ERW with memory parameter $p'$, while with probability $1-\alpha_{n+1}'$, the walker behaves as a time-inhomogeneous random walk on the integers.
  Note that the dynamic ERW is a generalization of the generalized ERW introduced by Shiozawa \cite{Shiozawa22GeneralizedERW}, and hence so is our model.
\end{example}

\begin{example}[The amnesic elephant random walk]
  \label{ex:AERW}
  If we set
  \begin{equation}
    \mu_{n, k} = \frac{\mu_{k}}{\sum_{k=1}^{n} \mu_{k}} \quad \text{for $1\le k\le n$},\label{eq:AERW_memory_array}
  \end{equation}
  where
  \begin{equation}
    \mu_{n} := \prod_{k=1}^{n-1} \left( 1 + \frac{\beta}{k}\right) = \frac{\Gamma(n+\beta)}{\Gamma(n)\Gamma(\beta+1)}
  \end{equation}
  for a nonnegative $\beta$, then we find that the memory array $\{\mu_{n, k} \colon 1\le k\le n\}$ is the same as that of the amnesic ERW introduced by Laulin \cite{Laulin22IntroduceingSmoothAmnesia}.
\end{example}

\begin{example}[The elephant random walk with restricted memory]
  \label{ex:ERWRestrictedMemory}
  Let $\mathfrak{M}_{n}$ be a subset of $\{1,\dots, n\}$, which is referred to as the memory of the elephant from the first $n$ steps.
  We set the memory array as
  \begin{equation}
    \mu_{n, k} =
    \begin{dcases*}
      \frac{1}{\# \mathfrak{M}_{n}} & if $k\in \mathfrak{M}_{n}$,\\
      0 & if $k\notin \mathfrak{M}_{n}$,
    \end{dcases*}
  \end{equation}
  where $\# \mathfrak{M}_{n}$ denotes the cardinality of $\mathfrak{M}_{n}$.
  Then, our model can be considered as the ERW with restricted memory \cite{GutStadmuller21_Variations_of_the_ERW,Ben-AriGreenMeredithPanzoTan21_finite-memory_elephant_random_walk_and_the_central_limit_theorem_for_additive_functionals} when $\alpha_{n} \equiv \alpha \in [0,1]$ and $\varepsilon_{n} \equiv 0$.
\end{example}
Related generalization involving drift or time-dependent memory have been studied in \cite{FanQi26ERWwithTime-DependentMemory, KubotaTakei19_Gaussian_fluctuation_for_superdiffusive_elephant_random_walks,Shiozawa22GeneralizedERW,zhang2024stochasticalgorithmapproachelephant}.
This generalization is also closely related to correlated Bernoulli processes.
For detailed results on these processes, see e.g., \cite{DreznerFarnum93GeneralizedBinomialDistribution,Heyde04AsymptoticsforCorrelatedBernoulliProcess,JamesJamesQi08LimitTheoremsforCorrelatedBernoulli,WuQiYang12AsymptoticsDependentBernoulliRVs,ZhangZhang15ASIPforDependentBernoulli,MiaoMaYang20AsymptoticBehaviorsforCorrelatedBernoulli,GavaRezende21SomeLimitTheoremsforDependentBernoulli}.

Even if we introduce the drift terms, our ERW is represented as a discrete-time stochastic integral of Volterra-type with respect to the innovation sequence.
Let $\mathcal{F}_{0}$ be the trivial $\sigma$-field, and $\mathcal{F}_{n}$ be the $\sigma$-field generated by $X_1,\dots, X_n$.
\begin{proposition}\label{prop:Volterra-type_representation_for_S_n}
  For each $n\ge 1$, let $c_{n, n} = 1$, and
\begin{equation}
  c_{n, j} = 1 + \sum_{k=j+1}^{n} \alpha_{k-1} \mu_{k-1, j}c_{n, k} \quad \text{for $1\le j \le n-1$},\label{eq:definition_cnj}
\end{equation}
and let $c_{n, j} = 0$ for $j > n$, $c_{0, j} = 0$ for all $j\ge 1$.
Then, we have
\begin{equation}
  S_{n} - E[S_{n}] = \sum_{j=1}^{n} c_{n, j} d_j,\label{eq:S_n_linear_conbination}
\end{equation}
where $d_{j} := X_j - E[X_j \mid \mathcal{F}_{j-1}]$.
\end{proposition}
The proof of Proposition \ref{prop:Volterra-type_representation_for_S_n} is given in Section \ref{sec:A_Volterra-type_representation_for_ERW}.

\section{Results}\label{sec:Results}
\subsection{Approximations of fractional Brownian motions}
  We are now ready to state our main results.
  By choosing appropriate parameters, the FBM and the Riemann--Liouville FBM arise as the scaling limit of our model.
\begin{theorem}[Approximation of the fractional Brownian motion]
  \label{thm:fractionalFCLT}
  Let $\varepsilon_{n} = 0$ for all $n\ge 1$.
  We define, for each integer $n\ge 1$,
  \begin{equation}
    \mu_{n}:= \prod_{k=1}^{n-1} \left(1 - \frac{\gamma}{k}\right)
    =
    \frac{\Gamma(n-\gamma)}{\Gamma(n)\Gamma(1-\gamma)}, \quad \text{and} \quad
    \nu_{n} := \frac{\gamma}{n}\cdot \frac{\Gamma(n-\gamma)}{\Gamma(n)\Gamma(1-\gamma)},\label{eq:FBM_mu_n_nu_n}
  \end{equation}
  for some $\gamma \in (0, 1/2)$.
  Here, the empty product is defined to be one.
  We set the memory parameters and the memory array as
  \begin{equation}
    \alpha_{n}
    = \frac{1}{\mu_{n+1}}
    \sum_{k=1}^{n} \mu_{k}\nu_{n+1-k},\quad \text{and} \quad
    \mu_{n, k}
    =
    \frac{\mu_{k}\nu_{n+1-k}}{\sum_{k=1}^{n} \mu_{k}\nu_{n+1-k}}.\label{eq:FBM_memory_parameters}
  \end{equation}
  Then, the ERW \eqref{eq:definition_ERW} is well-defined, and we have the following functional central limit theorem (FCLT) in the space $D[0,1]$ of right-continuous functions with left limits equipped with the Skorokhod topology:
  \begin{equation}
    \left\{ \frac{S_{\floor{nt}}}{\sigma_{n}} \colon t\in [0,1]\right\}\dlimit Z^{\gamma+1/2} \quad \text{as $n\to \infty$},\label{eq:convergence_in_distribution_to_FBM}
  \end{equation}
  where $Z^{\gamma+1/2}$ is a standard FBM with Hurst parameter $\gamma+1/2$, and $\sigma_{n} = \sqrt{\variance(S_n)} $.
\end{theorem}

Since the kernel of the Riemann--Liouville FBM has a simpler form than the FBM, we need $\{\nu_{n}\}_{n\ge 1}$ only in order to construct the Riemann--Liouville FBM.
\begin{theorem}[Approximation of the Riemann--Liouville fractional Brownian motion]
  \label{thm:RLfractionalFCLT}
  Let $\varepsilon_{n} = 0$ for all $n\ge 1$.
  We set the memory parameters and the memory array as
  \begin{equation}
    \alpha_{n} = \sum_{k=1}^{n} \nu_{k},\quad \text{and}\quad
    \mu_{n, k} = \frac{\nu_{n+1-k}}{\sum_{k=1}^{n} \nu_{k}},
  \end{equation}
  where the sequence $\{\nu_{n}\}_{n\ge 1}$ is defined by \eqref{eq:FBM_mu_n_nu_n}.
  Then, the ERW \eqref{eq:definition_ERW} is well-defined, and we have the following FCLT in $D[0,1]$ equipped with the Skorokhod topology:
  \begin{equation}
    \left\{ \frac{S_{\floor{nt}}}{\sigma_{n}} \colon t\in [0,1]\right\}
    \dlimit
    Z_{\RiemannLiouville}^{\gamma+1/2} \quad \text{as $n\to \infty$},\label{eq:convergence_in_distribution_to_RL-FBM}
  \end{equation}
  where $Z_{\RiemannLiouville}^{\gamma+1/2}$ is the Riemann--Liouville FBM with Hurst parameter $\gamma+1/2$ defined by \eqref{eq:RL-FBM}.
\end{theorem}

\begin{remark}
  We point out a relation between the walk in Theorems \ref{thm:fractionalFCLT} and \ref{thm:RLfractionalFCLT} and a moving average process.
Let $\{\varepsilon_{j}\}_{j=-\infty}^{\infty}$ be a sequence of independent and identically distributed random variables with mean $0$ and variance $1$, and $\displaystyle a_{n} = \frac{\Gamma(n+\gamma)}{\Gamma(n+1)\Gamma(\gamma)}$.
A suitably normalized partial-sum process of the following linear process
\begin{equation}
  Y_{n} := \sum_{k=0}^{\infty} a_{k} \varepsilon_{n-k}
\end{equation}
converges in distribution to an FBM with Hurst parameter $\gamma + 1/2$ (see e.g., \cite{Davydov71IPforStationaryProcesses,DedeckerMerlevedePeligrad11IPforLinearProcesses,KonstantopoulosSakhanenko04FBMforWeighteRandomSums,Taqqu75WeakconvergencetoFBM}).
The memory array in Theorems \ref{thm:fractionalFCLT} and \ref{thm:RLfractionalFCLT} includes a lag effect $n+1-k$, which allows the increments of the walk to be represented as a moving average of an innovation sequence.
Precisely speaking, the increments are asymptotically described as
\begin{equation}
  X_{n} \simeq  \sum_{k=0}^{n-1} a_{k} d_{n-k} \label{eq:StepsFERWAsymptoticallyMA}
\end{equation}
in $L^2$ sense (see the proof of Theorem \ref{thm:fractionalFCLT} in Section \ref{sec:FBM_ProofofLemmas} below),
where the summation is finite because we consider one-sided increments.
\end{remark}

\subsection{Scaling limit to a {G}aussian {V}olterra process}
The proofs of Theorems \ref{thm:fractionalFCLT} and \ref{thm:RLfractionalFCLT} are based on the following theorem, which provides a set of sufficient conditions for the scaling limit of our ERW to be a Gaussian Volterra process.
We call a function $K\colon [0, 1]^2 \to \reals$ an integrand of Volterra-type if $K(t, \cdot) \in L^2([0,1])$ for all $t$ and $K(t, s) = 0$ if $t < s$.
\begin{theorem}\label{thm:general_FCLT}
  Let $K$ be an integrand of Volterra-type.
  Suppose that there exist constants $\beta>0$ and $A>0$, and a deterministic strictly positive sequence $\{r_n\}_{n\ge1}$ satisfying $r_n\to\infty$ as $n\to \infty$ such that the following infinitesimality, covariance convergence, and tightness conditions hold for all $s,t\in[0,1]$:
  \begin{align}
    \lim_{n\to \infty} \frac{1}{r_n} \max_{1\le m\le n }\max_{1\le j\le m} |c_{m, j}| &=0,\label{eq:infinitesimality}\\
     \frac{1}{r_n^2} \sum_{j=1}^{n}c_{\floor{ns}, j} c_{\floor{nt}, j}E[d_j^2 \mid \mathcal{F}_{j-1}] &\plimit  \int_{0}^{1} K(t, u)K(s, u) du,\quad \text{and}\label{eq:convergence_of_covariance}\\
    \frac{1}{r_n^2} \sum_{j=1}^{n} (c_{\floor{nt}, j} - c_{\floor{ns}, j})^2 &\le A \left| \frac{\floor{nt} - \floor{ns}}{n}\right|^{\beta}\quad \text{for all $n\ge 1$}.\label{eq:tightness}
  \end{align}
  Here, $\plimit$ denotes convergence in probability.
  Then, 
  the process
  \begin{equation}
    \left\{\frac{S_{\floor{nt}} - E[S_{\floor{nt}}] }{r_n} \colon t\in [0,1]\right\}\label{eq:centered_partial-sum_process}
  \end{equation}
  converges in distribution to the Wiener integral
  \begin{equation}
    \left\{\int_{0}^{t} K(t, s) dB(s) \colon t\in [0,1] \right\}\label{eq:limiting_Wiener_integral}
  \end{equation}
  in $D[0,1]$ equipped with the Skorokhod topology. Here, $\{B(t) \colon t\in [0,1]\}$ is a standard Brownian motion.
\end{theorem}
\begin{remark}
  \begin{enumerate}[label = (\roman*), ref = \roman*]
    \item If we replace the condition \eqref{eq:convergence_of_covariance} with
  \begin{equation}
    \frac{1}{r_n^2} \sum_{j=1}^{n}c_{\floor{ns}, j} c_{\floor{nt}, j}E[d_j^2 \mid \mathcal{F}_{j-1}]\plimit R(t, s) \quad \text{as $n\to \infty$}
  \end{equation}
  for a covariance kernel $R(t, s)$, then the process \eqref{eq:centered_partial-sum_process} converges in distribution to a centered Gaussian process with covariance kernel $R$.
    \item If \eqref{eq:infinitesimality} and \eqref{eq:convergence_of_covariance} are fulfilled, then the finite-dimensional distributions of \eqref{eq:centered_partial-sum_process} converge to those of \eqref{eq:limiting_Wiener_integral}.
    \item The limiting process in Theorem \ref{thm:general_FCLT} has a modification that has paths of locally $\gamma$-H{\"o}lder continuity for every $0 < \gamma < \beta/2$.
    We verify this.
    Put
    \begin{equation}
      G(t) := \int_{0}^{t} K(t, s)dB(s).
    \end{equation}
    Noting that $0\le E[d_{j}^2 \mid \mathcal{F}_{j-1}] \le 1$ almost surely, we obtain, by \eqref{eq:tightness},
    \begin{equation}
      \frac{1}{r_{n}^2} \sum_{j=1}^{n} (c_{\floor{nt}, j} - c_{\floor{ns}, j})^2 E[d_{j}^2 \mid \mathcal{F}_{j-1}]\le  A\left|\frac{\floor{nt} - \floor{ns}}{n}\right|^{\beta}
    \end{equation}
    for all $n\ge 1$ almost surely, and hence letting $n\to \infty$, we have, by \eqref{eq:convergence_of_covariance}, and It{\^o}'s isometry,
    \begin{equation}
      E[|G(t) - G(s)|^{2}] = \int_{0}^{1} (K(t, u) - K(s, u))^{2} du \le A | t-s |^{\beta}.
    \end{equation}
    Since
    \begin{align}
      E[|G(t) - G(s)|^{2k}] &= (2k-1)!! (E[|G(t) - G(s)|^{2}])^{k}\\
      &\le (2k-1)!! A^{k} |t-s|^{k\beta},
    \end{align}
    if we take a positive integer $k$ so that $k\beta > 1$, then the process $G$ has a modification that has paths of locally $\gamma$-H{\"o}lder continuity for every $0 < \gamma < \beta/2$ due to the Kolmogorov--Chentsov theorem.
  \end{enumerate}
\end{remark}

\subsection{Scaling limit of previously studied nearest-neighbor elephant random walks}
The following corollary determines the limiting process of the amnesic ERW with time-dependent memory parameters and drift parameters in the subcritical regime, which includes the amnesic ERW \cite{Laulin22IntroduceingSmoothAmnesia} and the dynamic ERW \cite{Tokumitsu26FCLTforDynamicERW}.
By our Theorem \ref{thm:general_FCLT}, we can obtain the limiting process explicitly as a Wiener integral of Volterra-type in a unified approach.
\begin{corollary}
  \label{cor:amnesic_dynamic_ERW}
  Assume that the memory array is given by \eqref{eq:AERW_memory_array} for a nonnegative $\beta$.
  In addition, we suppose that $\varepsilon_{n} \to \varepsilon \in (-1, 1)$ and
  \begin{equation}
    \frac{1}{n} \sum_{k=1}^{n} \alpha_{k} \to \alpha \in \left( -1, \dfrac{2\beta+1}{2(\beta+1)}\right)\quad \text{as $n\to \infty$.}\label{eq:amnesic_dynamic_ERW_Cesaro_sum}
  \end{equation}
  Then, we have the following FCLT in $D[0,1]$ equipped with the Skorokhod topology: As $n\to \infty$,
          \begin{equation}
            \left\{ \frac{S_{\floor{nt}} - E[S_{\floor{nt}}]}{\sqrt{n}}\colon t\in [0, 1] \right\}\dlimit \left\{ \sqrt{1-\varepsilon^2} \int_{0}^{t} K(t, s)dB(s)\colon t\in [0,1] \right\},
          \end{equation}
          where
          \begin{equation}
            K(t, s) =
            \begin{dcases*}
              \indicator_{\{t\ge s\}} \left( \frac{\alpha(\beta+1)}{\alpha(\beta+1) -  \beta}\left(\frac{t}{s}\right)^{{\alpha(\beta+1)-\beta}} - \frac{\beta}{ \alpha(\beta+1) - \beta } \right) & if $\alpha \neq \frac{\beta}{1+\beta}$,\\
              \indicator_{\{t\ge s\}}\left(1+\beta\log \frac{t}{s}\right) & if $\alpha = \frac{\beta}{1+\beta}$.
            \end{dcases*}
          \end{equation}
\end{corollary}

\section{A Volterra-type representation for elephant random walks}
\label{sec:A_Volterra-type_representation_for_ERW}
In this section, we prove Proposition \ref{prop:Volterra-type_representation_for_S_n}.
By \eqref{eq:TransitionProb}, we have
\begin{equation}
  E[X_{n+1}\mid \mathcal{F}_{n}] = \alpha_{n} \sum_{k=1}^{n}\mu_{n, k} X_{k} + (1-\alpha_{n})\varepsilon_{n},\label{eq:ERW_step_conditional_expectation}
\end{equation}
and so
\begin{equation}
  E[X_{n+1}] = \alpha_{n} \sum_{k=1}^{n}\mu_{n, k} E[X_{k}] + (1-\alpha_{n})\varepsilon_{n}.\label{eq:ERW_step_expectation}
\end{equation}
Recall that $d_j = X_j - E[X_j \mid \mathcal{F}_{j-1}]$.

\begin{proof}[Proof of Proposition \ref{prop:Volterra-type_representation_for_S_n}]
  By \eqref{eq:ERW_step_conditional_expectation} and \eqref{eq:ERW_step_expectation},
  \begin{align}
    d_{j} &= X_{j} - E[X_{j} \mid \mathcal{F}_{j-1}] = X_{j} - \alpha_{j-1}\sum_{k=1}^{j-1}\mu_{j-1, k} X_k - (1-\alpha_{j-1})\varepsilon_{j-1}\\
    &= X_{j} - E[X_{j}] - \alpha_{j-1}\sum_{k=1}^{j-1}\mu_{j-1, k} (X_{k} - E[X_{k}]).
  \end{align}
  Letting $\widehat{X}_{j} := X_{j} - E[X_{j}]$, we have
\begin{align}
  \sum_{j=1}^{n} c_{n, j} d_j &= \sum_{j=1}^{n} c_{n, j} \widehat{X}_{j} - \sum_{j=2}^{n} c_{n, j} \alpha_{j-1} \sum_{k=1}^{j-1} \mu_{j-1, k} \widehat{X}_{k}\\
  &= \sum_{k=1}^{n} c_{n, k} \widehat{X}_{k} - \sum_{k=1}^{n-1} \sum_{j=k+1}^{n} c_{n, j}\alpha_{j-1} \mu_{j-1, k}  \widehat{X}_{k}\\
  &= \sum_{k=1}^{n-1} \left( c_{n, k} - \sum_{j=k+1}^{n} \alpha_{j-1} \mu_{j-1, k}c_{n, j} \right)  \widehat{X}_{k} + c_{n, n}  \widehat{X}_{n}\\
  &=S_n - E[S_{n}].
\end{align}
This completes the proof.
\end{proof}

\begin{remark}
  In the case where $\varepsilon_{n} = 0$ for all $n\ge 1$ mentioned in Section \ref{sec:IntroModelDescription}, since it holds that
  \begin{equation}
  d_{j}  = X_{j} - \alpha_{j-1}\sum_{k=1}^{j-1}\mu_{j-1, k} X_k\quad \text{for each $j\ge 2$},
\end{equation}
we obtain \eqref{eq:S_n_representation_without_drift} by the same calculation as above.
\end{remark}

\section{Proof of Theorem \ref{thm:general_FCLT}}
\label{sec:proof_general_FCLT}
In this section, we shall prove Theorem \ref{thm:general_FCLT}.

Let
\begin{equation}
  \xi_{n}(t) := \frac{1}{r_n} \sum_{j=1}^{\floor{nt}} c_{\floor{nt}, j} d_j,
\end{equation}
and $\displaystyle G(t) := \int_{0}^{t} K(t, s) dB(s)$.
The covariance kernel of $G$ is denoted by $R$, i.e.,
\begin{equation}
  R(t, s)
  :=
  \int_{0}^{1} K(t, u) K(s, u) du.
\end{equation}

By Theorem 13.5 of Billingsley \cite{Billingley992nd}, Theorem \ref{thm:general_FCLT} follows from the following two lemmas.
\begin{lemma}[Convergence of the finite-dimensional distributions]
  \label{lemma:general_FCLT_convergence_FDD}
  For any positive integer $m \ge 1$, and any reals $t_1,\dots, t_m \in [0,1]$, we have
  \begin{equation}
    (\xi_n(t_1),\dots,\xi_n(t_m)) \dlimit (G(t_1),\dots,G(t_m)) \quad \text{as $n\to \infty$}.
  \end{equation}
\end{lemma}
\begin{lemma}[Tightness]
  \label{lemma:general_FCLT_tightness}
  Fix $q > 1/\beta$. Then, there exists a positive constant $C$ such that
  \begin{equation}
    E[ |\xi_n(t) - \xi_n(s)|^{q} |\xi_n(u) - \xi_n(t)|^{q} ] \le C (u - s)^{q\beta}\label{eq:Lemma_tightness_target_inequality}
  \end{equation}
  holds for any $ 0 \le s\le t\le u\le 1$, and any integer $n \ge 1$.
\end{lemma}
\begin{proof}[Proof of Lemma \ref{lemma:general_FCLT_convergence_FDD}]
  Fix any integer $m\ge 1$, and any reals $t_1,\dots, t_m \in [0,1]$.
  By the Cram{\'e}r--Wold device, it is enough to show that
  \begin{equation}
    \sum_{k=1}^{m} a_k \xi_{n} (t_k)
    \dlimit
    N\left(0, \sum_{k=1}^{m}\sum_{\ell=1}^{m}a_{k}a_{\ell} R(t_{\ell}, t_k)\right)\quad \text{as $n\to \infty$}\label{eq:CramerWolddevice}
  \end{equation}
  for any $m$-tuple $(a_1, \dots, a_m) \in \reals^{m}$. Letting
  \begin{equation}
    \eta_{n, j} := \frac{1}{r_n} \left( \sum_{k=1}^{m} a_k c_{\floor{n t_{k}}, j} \right) d_j\quad \text{for each $j=1,\dots, n$},
  \end{equation}
  we find that $\{\eta_{n, j}, \mathcal{F}_{j}\}_{j=1}^{n}$ is a martingale difference sequence. Noting that $t_k \in [0,1]$ for each $k=1,\dots, m$, and that $c_{n, j} = 0$ when $j > n$, we have
  \begin{align}
    \sum_{j=1}^{n} \eta_{n, j} &= \sum_{j=1}^{n} \frac{1}{r_n} \left( \sum_{k=1}^{m} a_k c_{\floor{n t_{k}}, j} \right) d_j\\
    &= \sum_{k=1}^{m} a_k \sum_{j=1}^{n} \frac{1}{r_n} c_{\floor{nt_k}, j} d_j
    = \sum_{k=1}^{m} a_k \sum_{j=1}^{\floor{n t_{k}}} \frac{1}{r_n} c_{\floor{nt_k}, j} d_j
    = \sum_{k=1}^{m} a_k \xi_{n}(t_k).
  \end{align}
  We check the conditions of Corollary 3.1 of Hall and Heyde \cite{HallHeyde11980Martingale}.
  Let
  \begin{equation}
    \delta_n :=\sum_{k=1}^{m}|a_k| \frac{1}{r_n} \max_{1\le N\le n} \max_{1\le j\le N} |c_{N, j}|.
  \end{equation}
  Fix $\varepsilon > 0$. By \eqref{eq:infinitesimality}, there exists a deterministic positive integer $N$ such that $\delta_{n} < \varepsilon/2$ for all $n\ge N$, and, since $|d_j|\le 2$ a.s., we have
  \begin{equation}
    \max_{1\le j\le n} |\eta_{n, j}| \le 2 \delta_n < \varepsilon \quad \text{a.s.}
  \end{equation}
  for all $n \ge N$. Thus, for all $n \ge N$, we have
  \begin{equation}
    \sum_{j=1}^{n} E[|\eta_{n, j}|^2 \indicator\{|\eta_{n, j}| > \varepsilon\} \mid \mathcal{F}_{j-1}] = 0 \quad \text{a.s.}\label{eq:conditionalLindeberg}
  \end{equation}
  In addition, it follows from \eqref{eq:convergence_of_covariance} that
  \begin{align}
    \sum_{j=1}^{n} E[\eta_{n, j}^2 \mid \mathcal{F}_{j-1}] &= \frac{1}{r_n^2} \sum_{j=1}^{n} \left( \sum_{k=1}^{m} a_k c_{\floor{n t_{k}}, j} \right)^2 E[d_j^2\mid \mathcal{F}_{j-1}]\\
    &=\sum_{k=1}^{m}\sum_{\ell = 1}^{m} a_k a_{\ell}  \frac{1}{r_n^2}\sum_{j=1}^{n} c_{\floor{n t_{k}}, j} c_{\floor{n t_{\ell}}, j}E[d_j^2 \mid \mathcal{F}_{j-1}]\\
    &\plimit \sum_{k=1}^{m} \sum_{\ell = 1}^{m} a_k a_{\ell} R(t_{\ell}, t_{k}) \ge 0\quad \text{as $n\to \infty$.}\label{eq:convergence_of_quadraticvariation}
  \end{align}
  The equations \eqref{eq:conditionalLindeberg} and \eqref{eq:convergence_of_quadraticvariation} yield \eqref{eq:CramerWolddevice}, which completes the proof.
\end{proof}

\begin{proof}[Proof of Lemma \ref{lemma:general_FCLT_tightness}]
   By the Burkholder--Davis--Gundy inequality and \eqref{eq:tightness}, there exists a positive constant $C_{q}$ such that
  \begin{align}
    E[ |\xi_n(t) - \xi_n(s)|^{2q} ] &\le C_{q} E\left[ \left(\frac{1}{r_n^2} \sum_{j=1}^{n} (c_{\floor{nt}, j} - c_{\floor{ns}, j})^2 d_j^2 \right)^{q} \right]\\
    &\le C_{q} 4^{q} \left(\frac{1}{r_n^2} \sum_{j=1}^{n} (c_{\floor{nt}, j} - c_{\floor{ns}, j})^2\right)^{q}\\
    &\le C_{q}4^{q}A^{q} \left| \frac{\floor{nt} - \floor{ns}}{n}\right|^{q\beta}.\label{eq:difference_tightness}
  \end{align}
  By the Cauchy--Schwarz inequality and \eqref{eq:difference_tightness},
  \begin{align}
    E[ |\xi_n(t) - \xi_n(s)|^{q} &|\xi_n(u) - \xi_n(t)|^{q} ]\\
    &\le E[|\xi_n(t) - \xi_n(s)|^{2q}]^{1/2} E[|\xi_n(u) - \xi_n(t)|^{2q}]^{1/2}\\
    &\le C_{q}4^{q}A^{q} \left|\frac{\floor{nt} - \floor{ns}}{n}\right|^{(q\beta)/2} \left| \frac{\floor{nu} - \floor{nt}}{n}\right|^{(q\beta)/2}\\
    &\le C_{q}4^{q}A^{q} \left|\frac{\floor{nu} - \floor{ns}}{n}\right|^{q\beta}.\label{eq:tightness_ineq}
  \end{align}
  If $u - s <1/n$, then the left-hand side of \eqref{eq:tightness_ineq} vanishes. If $u - s \ge 1/n$, it follows from $\floor{nu} \le nu$ and $-\floor{ns} \le -ns + 1$ that
  \begin{equation}
    \left|\frac{\floor{nu} - \floor{ns}}{n}\right|^{q\beta}
    \le \left(u - s + \frac{1}{n} \right)^{q\beta}
    \le 2^{q\beta} (u-s)^{q\beta}.
  \end{equation}
  Thus, \eqref{eq:Lemma_tightness_target_inequality} holds.
\end{proof}

\section{Proof of Theorem \ref{thm:fractionalFCLT}}
\label{sec:proof_FBM}

\subsection{Strategy of the proof}\label{sec:outline_of_the_proof_FBM}
Based on the work by Molchan and Golosov \cite{MolchanGolosov69GausssianStationaryProcesses}, the FBM can be represented as the following Wiener integral of Volterra-type:
\begin{equation}
  Z^{H} (t) = \int_{0}^{t} K_{H}(t, s) dB(s),\quad t\ge 0,
\end{equation}
where
\begin{align}
  K_{H}(t, s) &:= \indicator_{\{t\ge s\}} c_{H} \left[ \left(\frac{t}{s}\right)^{H-1/2}(t-s)^{H-1/2}\right.\\
  &\quad\left. - (H-1/2)s^{1/2-H}\int_{s}^{t} u^{H-3/2}(u-s)^{H-1/2} du\right],
\end{align}
with the normalizing constant $c_{H}$ defined by \eqref{eq:FBM_normalizing_constant}.
For $H \in (1/2, 1)$, the kernel $K_{H}$ has the simple form
\begin{equation}
  K_{H}(t, s) = \indicator_{\{t\ge s\}} c_{H} (H-1/2) s^{1/2-H} \int_{s}^{t} u^{H-1/2}(u-s)^{H-3/2} du.\label{eq:FBM_kernel_H_bigger_1/2}
\end{equation}
We frequently use the following estimation of the kernel $K_{H}$.
\begin{proposition}[{Parczewski \cite[Proposition 1]{Parczewski14fractionalDonsker}}]
  \label{prop:FBM_kernel_bound}
  For all $H \in (1/2, 1)$, and all $0< s < t < t' \le 1$,
  \begin{equation}
    |K_{H}(t', s) - K_{H}(t, s) | \le c_{H} s^{1/2-H}|t'-t|^{H-1/2},\label{eq:FBM_kernel_diff_bound}
  \end{equation}
  and
  \begin{equation}
    K_{H}(t, s) \le c_{H} s^{1/2 - H}.\label{eq:FBM_kernel_bound}
  \end{equation}
\end{proposition}

In order to prove Theorem \ref{thm:fractionalFCLT}, we verify the conditions of Theorem \ref{thm:general_FCLT}.
The infinitesimality and tightness conditions can be directly checked, but the proof of the convergence of the covariance is separated into two parts; the weak law of large numbers for the predictable quadratic variation, and the mean-square approximation of the kernel $K_{H}$.

The main steps of our proof are divided into the following five lemmas.
Throughout this section, we let $H := \gamma + 1/2$.
\begin{lemma}[{Expression of the coefficients}]
  \label{lemma:FBM_explicit_representation_of_c_nm}
  For each $1\le j\le n$, we have
  \begin{align}
    c_{n, j}
    &=\sum_{k=j}^{n} \frac{\mu_{j}}{\mu_{k}}\cdot\frac{\Gamma(k-j+\gamma)}{\Gamma(\gamma)\Gamma(k-j+1)}\\
    &= \frac{\Gamma(j-\gamma)}{\Gamma(j)\Gamma(\gamma)} \sum_{k=j}^{n} \frac{\Gamma(k)\Gamma(k-j+\gamma)}{\Gamma(k-\gamma)\Gamma(k-j+1)}.\label{eq:FBM_cnj_representation}
  \end{align}
\end{lemma}
 
\begin{lemma}[Infinitesimality condition]
  \label{lemma:FBM_infinitesimal_condition}
  We have
  \begin{equation}
    \max_{1\le m\le n} \max_{1\le j\le m} |c_{m, j}| = O(n^{2\gamma}) \quad \text{as $n\to \infty$},
  \end{equation}
  where $x_{n} = O(y_{n})$ as $n\to \infty$ means that there exists a positive constant $C$ such that $|x_{n}| \le C |y_{n}|$ for all sufficiently large $n$.
\end{lemma}

\begin{lemma}[Weak law of large numbers for the predictable quadratic variation]
  \label{lemma:FBM_WLLN_for_predictable_quadratic_variation}
  There exists a deterministic positive constant $v > 0$ such that
  \begin{equation}
    \frac{1}{n} \sum_{j=1}^{n} E[d_{j}^2 \mid \mathcal{F}_{j-1}] \plimit v \quad \text{as $n\to \infty$}.
  \end{equation}
\end{lemma}

\begin{lemma}[Mean-square approximation of the kernel]
  \label{lemma:FBM_Mean-square_approximation}
  For any $t\in (0,1]$,
  \begin{equation}
    \frac{1}{n}\sum_{j=1}^{n} \left| \frac{c_{H}\Gamma(\gamma+1)}{n^{\gamma}} c_{\floor{nt}, j} - K_{H}\left(t, \frac{j}{n}\right) \right|^2 \to 0\quad \text{as $n\to \infty$}.
  \end{equation}
\end{lemma}

\begin{lemma}[Tightness condition]
  \label{lemma:FBM_Tightness_condition}
  There exists a positive constant $A > 0$ such that
  \begin{equation}
    \frac{1}{n^{2H}} \sum_{j=1}^{n} (c_{\floor{nt}, j} - c_{\floor{ns}, j})^2 \le A \left|\frac{\floor{nt} - \floor{ns}}{n}\right|^{2H}
  \end{equation}
  for any $s, t\in [0,1]$, and any $n\ge 1$.
\end{lemma}

We first prove Theorem \ref{thm:fractionalFCLT} assuming the above five lemmas, which shall be proved later.
\begin{proof}[Proof of Theorem \ref{thm:fractionalFCLT}]
  By Lemmas \ref{lemma:FBM_infinitesimal_condition} and \ref{lemma:FBM_Tightness_condition}, it is sufficient to show the convergence of the covariance.

  Fix $s, t\in [0,1]$.
  If $s=0$ or $t=0$, the condition is obviously fulfilled.
  We suppose that $s\neq 0$, and $t\neq 0$.
  Note that $\floor{ns}\ge 1$ and $\floor{nt} \ge 1$ for $n$ sufficiently large.
  Let
  \begin{equation}
    C_{H} := c_{H}\Gamma(\gamma+1).
  \end{equation}
  Using
  \begin{equation}
    ab-cd = a(b-d) + b(a-c) - (a-c)(b-d)\label{eq:ab-cd_a_b-d_plus_b_a-c_minus_a-c_b-d}
  \end{equation}
  for any $a,b,c$ and $d$, and the Cauchy--Schwarz inequality, we have, with probability one,
  \begin{align}
    \Biggl|\frac{1}{n}&\sum_{j=1}^{n} \Biggl(\frac{C_{H}^{2}c_{\floor{ns}, j}c_{\floor{nt}, j}}{n^{2\gamma}} - K_{H}\left(s,\frac{j}{n}\right)K_{H}\left(t,\frac{j}{n}\right) \Biggr) E[d_{j}^2 \mid \mathcal{F}_{j-1}] \Biggr|\\
    &\le \left(\frac{1}{n}\sum_{j=1}^{n} \left| \frac{C_{H} c_{\floor{nt}, j}}{n^{\gamma}} \right|^{2}\right)^{1/2}
    \left(\frac{1}{n} \sum_{j=1}^{n}\left|\frac{C_{H} c_{\floor{ns}, j}}{n^{\gamma}} - K_{H}\left(s,\frac{j}{n}\right)\right|^{2} \right)^{1/2}\\
    &+ \left(\frac{1}{n}\sum_{j=1}^{n} \left|\frac{C_{H} c_{\floor{ns}, j}}{n^{\gamma}} \right|^{2} \right)^{1/2}
    \left(\frac{1}{n} \sum_{j=1}^{n}\left|\frac{C_{H} c_{\floor{nt}, j}}{n^{\gamma}} - K_{H}\left(t,\frac{j}{n}\right)\right|^{2} \right)^{1/2}\\
    &+\Biggl(\frac{1}{n} \sum_{j=1}^{n}\left|\frac{C_{H} c_{\floor{ns}, j}}{n^{\gamma}} - K_{H}\left(s,\frac{j}{n}\right)\right|^{2} \Biggr)^{1/2}\\
    &\quad \times\Biggl(\frac{1}{n} \sum_{j=1}^{n}\left|\frac{C_{H} c_{\floor{nt}, j}}{n^{\gamma}} - K_{H}\left(t,\frac{j}{n}\right)\right|^{2} \Biggr)^{1/2}\label{eq:FBM_coefficients_l2-approximation}
  \end{align}
  since $0\le E[d_{j}^2 \mid \mathcal{F}_{j-1}] \le 1$ almost surely.
  By the triangle inequality, and the fact that $(|a| + |b| )^2 \le 2(|a|^2 + |b|^2)$ for any $a, b\in \reals$,
  \begin{equation}
    \frac{1}{n} \sum_{j=1}^{n} \left| \frac{C_{H} c_{\floor{nt}, j}}{n^{\gamma}} \right|^{2}
    \le \frac{2}{n}\sum_{j=1}^{n} \left|\frac{C_{H} c_{\floor{nt}, j}}{n^{\gamma}}- K_{H}\left(t, \frac{j}{n}\right)\right|^{2}
    + \frac{2}{n} \sum_{j=1}^{n} \left|K_{H}\left(t, \frac{j}{n}\right)\right|^{2}.\label{eq:FBM_coefficients_l2}
  \end{equation}
  The first term of the RHS converges to $0$ as $n\to \infty$ by Lemma \ref{lemma:FBM_Mean-square_approximation}.
  By \eqref{eq:FBM_kernel_bound},
  \begin{equation}
    \frac{1}{n}\sum_{j=1}^{n} \left|K_{H}\left(t, \frac{j}{n}\right)\right|^{2}
    \le
    \frac{c_{H}^{2}}{n}\sum_{j=1}^{n}\left(\frac{j}{n}\right)^{-2\gamma}
    \le
    \frac{c_{H}^{2}}{1-2\gamma}.
  \end{equation}
  Thus,
  \begin{equation}
    \limsup_{n\to \infty}\frac{1}{n} \sum_{j=1}^{n} \left| \frac{C_{H} c_{\floor{nt}, j}}{n^{\gamma}} \right|^{2}
    \le \frac{2c_{H}^{2}}{1-2\gamma}.\label{eq:FBM_c_nj_square_sum_bound}
  \end{equation}
  Noting that the function $x\mapsto K_{H}(s, x)K_{H}(t, x)$ is continuous on the interval $(0, \min\{s,t\}]$, and in $L^{1}((0,1])$, we have,
  by \eqref{eq:FBM_coefficients_l2-approximation},
  Lemma \ref{lemma:FBM_Mean-square_approximation},
  Lemma \ref{lemma:FBM_WLLN_for_predictable_quadratic_variation},
  and Proposition \ref{prop:appendix_weighted_Riemann_summation_unbounded_function},
  \begin{align}
    &\lim_{n\to \infty} \frac{C_{H}^{2}}{n^{2\gamma+1}}\sum_{j=1}^{n} c_{\floor{ns}, j}c_{\floor{nt}, j}E[d_{j}^2 \mid \mathcal{F}_{j-1}]\\
    &= \lim_{n\to \infty} \frac{1}{n}\sum_{j=1}^{n} K_{H}\left(s,\frac{j}{n}\right)K_{H}\left(t,\frac{j}{n}\right) E[d_{j}^2\mid\mathcal{F}_{j-1}]\\
    &= v\int_{0}^{1} K_{H}(s, u) K_{H} (t, u) du\quad \text{in probability}.\label{eq:FBM_convergence_of_the_covariance}
  \end{align}
  Noting that $H < 1$, we have
  \begin{align}
    E[S_{n}] &= (2q-1) c_{n, 1} = (2q-1) \frac{\Gamma(1-\gamma)}{\Gamma(\gamma)} \sum_{k=1}^{n} \frac{\Gamma(k-1+\gamma)}{\Gamma(k-\gamma)}\\
    &= O\left(\sum_{k=1}^{n} k^{-1+2\gamma}\right) =  O(n^{2\gamma}) = o(n^{H})\quad \text{as $n\to \infty$}\label{eq:FBM_expectation_asymptotics}
  \end{align}
  by \eqref{eq:S_n_representation_without_drift}, \eqref{eq:FBM_cnj_representation}, and Stirling's formula for the gamma function.
  Here, $x_{n} = o(y_{n})$ as $n\to \infty$ means that $x_{n}/y_{n}$ converges to $0$ as $n$ tends to infinity.
  Thus, by Theorem \ref{thm:general_FCLT},
  \begin{equation}
    \left\{C_{H}v^{-1/2}\frac{S_{\floor{nt}}}{n^{H}}\colon t\in [0,1]\right\} \dlimit Z^{H}.\label{eq:FBM_converges_distr_scaled_n^H}
  \end{equation}
  We finally analyze the asymptotic behavior of the variance $\sigma_{n}^{2}$.
  By \eqref{eq:FBM_c_nj_square_sum_bound}, we obtain
  \begin{equation}
    \left|\frac{C_{H}^{2}}{n^{2\gamma+1}}\sum_{j=1}^{n} c_{n, j}^{2} E[d_{j}^2 \mid \mathcal{F}_{j-1}]\right| \le \sup_{n\ge 1} \frac{1}{n} \sum_{j=1}^{n} \left| \frac{C_{H} c_{n, j}}{n^{\gamma}} \right|^{2} <+\infty\quad \text{a.s.,}
  \end{equation}
  and hence the sequence
  \begin{equation}
    \left\{\frac{C_{H}^{2}}{n^{2\gamma+1}}\sum_{j=1}^{n} c_{n, j}^{2} E[d_{j}^2 \mid \mathcal{F}_{j-1}]\colon n\ge 1\right\}
  \end{equation}
  is uniformly integrable.
  Thus, we have, by Lemma \ref{lemma:FBM_WLLN_for_predictable_quadratic_variation},
  \begin{align}
    \frac{1}{n^{2\gamma+1}} \sum_{j=1}^{n} c_{n, j}^{2} E[d_{j}^{2}]
    &=
    E\left[ \frac{1}{n^{2\gamma+1}}\sum_{j=1}^{n} c_{n, j}^{2} E[d_{j}^{2}\mid \mathcal{F}_{j-1}] \right]
    \to  C_{H}^{-2}v
  \end{align}
  as $n\to \infty$, and hence it follows from \eqref{eq:FBM_expectation_asymptotics} that
  \begin{equation}
    \sigma_{n}^{2} \sim C_{H}^{-2} v \cdot n^{2H} \quad \text{as $n\to \infty$,}\label{eq:FBM_variance_asymptotics}
  \end{equation}
  which proves Theorem \ref{thm:fractionalFCLT} together with \eqref{eq:FBM_converges_distr_scaled_n^H} and Slutsky's theorem.
\end{proof}

\subsection{Proof of Lemmas}
\label{sec:FBM_ProofofLemmas}
\begin{proof}[Proof of Lemma \ref{lemma:FBM_explicit_representation_of_c_nm}]
  We first note that
  \begin{equation}
    \frac{\Gamma(n+a)}{\Gamma(n)} \sim n^{a} \quad \text{as $n\to \infty$}\label{eq:Gamma_function_asymptotics}
  \end{equation}
  for all $a\in \reals$ by Stirling's formula for the gamma function, and hence
\begin{equation}
  \mu_{n} = \frac{\Gamma(n-\gamma)}{\Gamma(n)\Gamma(1-\gamma)} \sim \frac{1}{\Gamma(1-\gamma)}n^{-\gamma} \quad \text{as $n\to \infty$,}\label{eq:FBM_mu_n_asymptotics}
\end{equation}
and
\begin{equation}
  \nu_{n} = \frac{\gamma}{n} \mu_{n} \sim \frac{\gamma}{\Gamma(1-\gamma)} n^{-\gamma-1}\quad \text{as $n\to \infty$.}
\end{equation}
By definition of the memory parameters and the memory array,
\begin{equation}
  \alpha_{n} \mu_{n, j} = \frac{\mu_{j}}{\mu_{n+1}} \nu_{n+1-j},
\end{equation}
and so we have
\begin{align}
  c_{n, j} - c_{n-1, j} &= \sum_{k=j+1}^{n} \alpha_{k-1}\mu_{k-1, j} (c_{n, k} - c_{n-1, k})\\
  &= \sum_{k=j+1}^{n} \frac{\mu_{j}}{\mu_{k}} \nu_{k-j} (c_{n, k} - c_{n-1, k})
\end{align}
by \eqref{eq:definition_cnj}.
Fix $n\ge 2$.
Letting $b_{j} = \mu_{j}^{-1} (c_{n, j} - c_{n-1, j})$, we find that the above equation can be rewritten as
\begin{equation}
  b_{j} = \sum_{k=j+1}^{n} \nu_{k-j} b_{k},
\end{equation}
or equivalently,
\begin{equation}
  b_{n-\ell} = \sum_{k=1}^{\ell} \nu_{k} b_{n-\ell + k}.\label{eq:FBM_b_n_convolution}
\end{equation}
In order to determine $b_{j}$, we use the generating functions:
\begin{equation}
  f(x) := \sum_{k=1}^{\infty} \nu_{k} x^{k},\quad \text{and}\quad g_n(x) := \sum_{k=0}^{\infty} b_{n-k} x^{k},
\end{equation}
where $b_{k} = 0$ if $k\le 0$.
It follows from \eqref{eq:FBM_b_n_convolution} that
\begin{align}
  f(x) g_{n}(x) &= \sum_{\ell=1}^{\infty} \left(\sum_{k=1}^{\ell} \nu_{k} b_{n-\ell+k}\right) x^{\ell}\\
  &= \sum_{\ell=1}^{n} b_{n-\ell} x^{\ell} = g_n(x) - b_n \mod x^{n},
\end{align}
and hence
\begin{equation}
  g_{n} (x) = \frac{b_{n}}{1-f(x)} \mod x^{n}.\label{eq:g_n_modulo_x^n_plus_1}
\end{equation}
By definition of $\mu_{n}$, we have
\begin{equation}
  (1-x)^{\gamma-1} = \sum_{k=1}^{\infty} \binom{\gamma-1}{k-1} (-x)^{k-1} = \sum_{k=1}^{\infty} \mu_{k} x^{k-1},
\end{equation}
and so
\begin{align}
  f(x) &= \sum_{k=1}^{\infty} \nu_{k} x^{k}=\sum_{k=1}^{\infty} \mu_{k} x^{k} - \sum_{k=1}^{\infty} \mu_{k+1}x^{k}\\
  &=x(1-x)^{\gamma-1} - \left((1-x)^{\gamma-1} - 1\right)
  = 1- (1-x)^{\gamma}.\label{eq:FBM_nu_k_GeneratingFunction}
\end{align}
Noting that $b_{n} = \mu_{n}^{-1}$, we obtain, by \eqref{eq:g_n_modulo_x^n_plus_1},
\begin{equation}
  b_{n-k} = \mu_{n}^{-1}\cdot (-1)^{k} \binom{-\gamma}{k},
\end{equation}
and since $c_{n, j} -c_{n-1, j} = \mu_{j}b_{j}$, we have
\begin{equation}
  c_{n, j} - c_{n-1, j} = \mu_{j}\mu_{n}^{-1} (-1)^{n-j} \binom{-\gamma}{n-j} = \frac{\mu_{j}\Gamma(n-j+\gamma)}{\mu_{n}\Gamma(\gamma)\Gamma(n-j+1)}.\label{eq:FBM_c_nj-c_n-1j}
\end{equation}
Thus, it follows that
\begin{align}
  c_{n, j} &= \sum_{k=j+1}^{n} (c_{k, j} - c_{k-1, j}) + c_{j, j}
  = 1 + \sum_{k=j+1}^{n} \frac{\mu_{j}\Gamma(k-j+\gamma)}{\mu_{k}\Gamma(\gamma)\Gamma(k-j+1)}\\
  &= \sum_{k=j}^{n} \frac{\mu_{j}\Gamma(k-j+\gamma)}{\mu_{k}\Gamma(\gamma)\Gamma(k-j+1)}
  =  \frac{\Gamma(j-\gamma)}{\Gamma(j)\Gamma(\gamma)} \sum_{k=j}^{n} \frac{\Gamma(k)\Gamma(k-j+\gamma)}{\Gamma(k-\gamma)\Gamma(k-j+1)},
\end{align}
which completes the proof.
\end{proof}

\begin{proof}[Proof of Lemma \ref{lemma:FBM_infinitesimal_condition}]
Since
\begin{equation}
  \mu_{n+1} = \left(1 - \frac{\gamma}{n}\right) \mu_{n} \le \mu_{n}
\end{equation}
for each $n\ge 1$, we obtain, by \eqref{eq:FBM_cnj_representation},
\begin{equation}
  c_{m, j} \le \frac{\mu_{1}}{\mu_{n}\Gamma(\gamma)} \sum_{k=0}^{n-j} \frac{\Gamma(k+\gamma)}{\Gamma(k+1)}
  \le \frac{\mu_{1}}{\mu_{n}\Gamma(\gamma)} \sum_{k=0}^{n} \frac{\Gamma(k+\gamma)}{\Gamma(k+1)}
\end{equation}
for $1\le j\le m\le n$.
By \eqref{eq:Gamma_function_asymptotics} and \eqref{eq:FBM_mu_n_asymptotics},
\begin{equation}
  \max_{1\le m\le n} \max_{1\le j\le m} |c_{m, j}| \le O(n^{\gamma})\sum_{k=1}^{n} k^{\gamma - 1} = O(n^{2\gamma}) \quad \text{as $n\to \infty$.}
\end{equation}
This completes the proof.
\end{proof}

\begin{proof}[Proof of Lemma \ref{lemma:FBM_WLLN_for_predictable_quadratic_variation}]
  Since $d_j^2 - E[d_j^2 \mid \mathcal{F}_{j-1}] = -2 d_j E[X_j \mid\mathcal{F}_{j-1}]$ a.s.,
  we have
  \begin{align}
    E\left[ \left| \frac{1}{n}\sum_{j=1}^{n}\left( d_j^2 - E[d_j^2\mid \mathcal{F}_{j-1}]\right) \right|^2 \right] &= \frac{4}{n^2} E\left[ \left| \sum_{j=1}^{n} d_j E[X_j \mid \mathcal{F}_{j-1}] \right|^2 \right]\\
    &=\frac{4}{n^2} \sum_{j=1}^{n} E\left[ d_j^2 (E[X_j \mid \mathcal{F}_{j-1}])^2 \right]\\
    &\le \frac{16}{n} \to 0 \quad \text{as $n\to \infty$}.
  \end{align}
  Thus, it is enough to show that
  \begin{equation}
    \frac{1}{n} \sum_{j=1}^{n} d_j^2 \plimit v\quad \text{as $n\to \infty$}
  \end{equation}
  for a positive constant $v$.

  By \eqref{eq:FBM_c_nj-c_n-1j},
  \begin{align}
    X_{n} - E[X_{n}]
    &= \sum_{j=1}^{n} c_{n, j}d_j
    - \sum_{j=1}^{n-1}c_{n-1, j}d_j
    = \sum_{j=1}^{n} ( c_{n, j} - c_{n-1, j})d_j\\
    &= \frac{1}{\Gamma(\gamma)} \sum_{j=1}^{n} \frac{\mu_{j}}{\mu_{n}}\cdot \frac{\Gamma(n-j+\gamma)}{\Gamma(n-j+1)}d_j.
    \label{eq:FBM_X_n_martingale_representation}
  \end{align}
  Put $a_{0} := 1$, and
  \begin{equation}
    a_{r} := \frac{\Gamma(r+\gamma)}{\Gamma(\gamma)\Gamma(r+1)}\quad \text{for $r\ge 1$}.
  \end{equation}
  Using $a_{r}$, \eqref{eq:FBM_X_n_martingale_representation} can be rewritten as
  \begin{equation}
    X_{n} - E[X_{n}]
    =
    \frac{1}{\mu_{n}} \sum_{r=0}^{n-1} a_{r} \mu_{n-r}d_{n-r}.\label{eq:FBM_X_n_martingale_representation_2}
  \end{equation}
  For any positive integer $M > 0$, $X_{n}^{(M)}$ denotes
  \begin{equation}
    X_{n}^{(M)} := \sum_{r=0}^{M} a_{r} d_{n-r},\label{eq:FBM_X_n^M_ApproximatedSum}
  \end{equation}
  where $d_{r} := 0$ if $r\le 0$.
  We shall show
  \begin{equation}
    \lim_{M\to \infty} \limsup_{n\to \infty} \frac{1}{n} \sum_{j=1}^{n} E[ |X_{j} - X_{j}^{(M)} |^2 ] = 0.\label{eq:X_j_kinnji}
  \end{equation}
  By \eqref{eq:S_n_representation_without_drift},
  \begin{equation}
    E[X_{n}]
    =
    E[X_{1}] (c_{n, 1} - c_{n-1, 1})
    =
    \frac{E[X_{1}]\Gamma(1-\gamma)}{\Gamma(\gamma)}\cdot \frac{\Gamma(n+\gamma-1)}{\Gamma(n-\gamma)}.
  \end{equation}
  It follows from \eqref{eq:Gamma_function_asymptotics} that
  \begin{equation}
    E[X_{n}] = O(n^{2\gamma-1})\quad \text{as $n\to \infty$},
  \end{equation}
  and so
  \begin{equation}
    \lim_{n\to \infty}
    \frac{1}{n}\sum_{j=1}^{n} E[X_{j}]^{2} = 0.
  \end{equation}
  Put $Y_{n} := X_{n} - E[X_{n}]$.
  Noting that
  \begin{equation}
    E[|X_{j} - X_{j}^{(M)}|^{2}]
    \le
    2E[|Y_{j} - X_{j}^{(M)} |^{2}]
    +
    2E[X_{j}]^{2},
  \end{equation}
  we obtain, for a fixed $M$,
  \begin{equation}
    \limsup_{n\to \infty} \frac{1}{n} \sum_{j=1}^{n} E[ |X_{j} - X_{j}^{(M)} |^2 ]
    \le
    \limsup_{n\to \infty} \frac{2}{n} \sum_{j=M+1}^{n} E[ |Y_{j} - X_{j}^{(M)} |^2 ].\label{eq:X_j_X_j^M_kinji}
  \end{equation}
  If $j > M$, then, by the orthogonality and the uniform boundedness of $\{d_n\}_{n\ge 1}$,
  \begin{equation}
    E[|Y_{j} - X_{j}^{(M)}|^{2}]
    \le
    4\sum_{r=0}^{M} a_{r}^{2} \left(\frac{\mu_{j-r}}{\mu_{j}} - 1\right)^{2}
    +
    4\sum_{r=M+1}^{j-1} a_{r}^{2} \left(\frac{\mu_{j-r}}{\mu_{j}}\right)^{2},
  \end{equation}
  and so exchanging the summation, we have
  \begin{align}
    \frac{1}{n} \sum_{j=M+1}^{n} E[ |Y_{j} - X_{j}^{(M)} |^2 ]
    &\le
    4\sum_{r=0}^{M} a_{r}^{2} \cdot \frac{1}{n}\sum_{j=M+1}^{n} \left(\frac{\mu_{j-r}}{\mu_{j}} - 1\right)^{2}\\
    &\quad +
    4\sum_{r=M+1}^{n-1} a_{r}^{2}\cdot \frac{1}{n}\sum_{j=r+1}^{n} \left(\frac{\mu_{j-r}}{\mu_{j}}\right)^{2}.\label{eq:X_j_X_j^M_kinji_summation}
  \end{align}
  For a fixed $r$, it follows that
  \begin{equation}
    \frac{\mu_{j-r}}{\mu_{j}} \to 1 \quad \text{as $j\to \infty$,}
  \end{equation}
  and hence the Ces{\`a}ro sum converges to zero:
  \begin{equation}
    \frac{1}{n}\sum_{j=M+1}^{n} \left(\frac{\mu_{j-r}}{\mu_{j}} - 1\right)^{2}
    \to
    0 \quad \text{as $n\to \infty$.}
  \end{equation}
  By \eqref{eq:Gamma_function_asymptotics}, there exists a positive constant $C$, which is independent of $j$ and $r$, such that
  \begin{equation}
    \left(\frac{\mu_{j-r}}{\mu_{j}}\right)^{2}
    \le
    C\left(\frac{j}{j-r}\right)^{2\gamma},
  \end{equation}
  and so it holds that
  \begin{equation}
    \frac{1}{n}\sum_{j=r+1}^{n} \left(\frac{\mu_{j-r}}{\mu_{j}}\right)^{2}
    \le \frac{C}{n} \sum_{j=r+1}^{n} j^{2\gamma}(j-r)^{-2\gamma}
    \le Cn^{2\gamma-1}\sum_{j=1}^{n} j^{-2\gamma}
    \le \frac{C}{1-2\gamma}.
  \end{equation}
  Therefore, it follows from \eqref{eq:X_j_X_j^M_kinji} and \eqref{eq:X_j_X_j^M_kinji_summation} that
  \begin{equation}
    \limsup_{n\to \infty} \frac{1}{n} \sum_{j=1}^{n} E[ |Y_{j} - X_{j}^{(M)} |^2 ]\le \frac{4C}{1-2\gamma}\sum_{r=M+1}^{\infty} a_{r}^{2},
  \end{equation}
  which implies \eqref{eq:X_j_kinnji}.

  Furthermore, noting that
  \begin{align}
    X_{j}^2 - (X_{j}^{(M)})^2
    &=
    X_{j}^2 - (X_{j} - (X_{j} - X_{j}^{(M)}))^2\\
    &=
    2X_{j} (X_{j} - X_{j}^{(M)}) - (X_{j} - X_{j}^{(M)})^2,
  \end{align}
  we have, by the Cauchy--Schwarz inequality,
  \begin{align}
    &\left|E\left[\frac{1}{n} \sum_{j=1}^{n} X_j^2 - \frac{1}{n} \sum_{j=1}^{n} (X_{j}^{(M)})^2\right]\right|\\
    &\le
    E \left[\left|\frac{1}{n} \sum_{j=1}^{n} X_j^2 - \frac{1}{n} \sum_{j=1}^{n} (X_{j}^{(M)})^2\right|\right]\\
    &\le
    \frac{2}{n} \sum_{j=1}^{n} E[|X_{j} - X_{j}^{(M)}|]
    +
    \frac{1}{n} \sum_{j=1}^{n} E[|X_{j} - X_{j}^{(M)} |^2 ]\\
    &\le
    \frac{2}{n} \sum_{j=1}^{n} E[|X_{j} - X_{j}^{(M)}|^2]^{1/2}
    +
    \frac{1}{n} \sum_{j=1}^{n} E[|X_{j} - X_{j}^{(M)} |^2 ].
  \end{align}
  Since $|X_j|=1$ a.s., we obtain
  \begin{equation}
    \lim_{M\to \infty}
    \limsup_{n\to \infty}
    E\left[\left|1 - \frac{1}{n}\sum_{j=1}^{n} (X_j^{(M)})^2 \right|\right]
    =
    0\label{eq:X_j^M_kinnji}
  \end{equation}
  by \eqref{eq:X_j_kinnji}.
  For fixed $M$, we have
  \begin{align}
    \frac{1}{n} \sum_{j=1}^{n} |X_{j}^{(M)} |^2 &= \frac{1}{n}\sum_{j=1}^{n} \sum_{r=0}^{M} a_{r}^2 d_{j-r}^2 + \frac{2}{n} \sum_{j=1}^{n} \sum_{0\le r < s\le M}^{} a_{r} a_{s} d_{j-r} d_{j-s}\\
    &= \sum_{r=0}^{M} a_{r}^2 \frac{1}{n}\sum_{j=1}^{n} d_{j-r}^2 + 2\sum_{0\le r < s\le M}^{} a_{r} a_{s} \frac{1}{n} \sum_{j=1}^{n} d_{j-r} d_{j-s}\\
    &= \sum_{r=0}^{M} a_{r}^2 \frac{1}{n} \sum_{j=1}^{n-r} d_{j}^2 + 2\sum_{0\le r < s\le M}^{} a_{r} a_{s} \frac{1}{n} \sum_{j=1}^{n} d_{j-r} d_{j-s}.\label{eq:square_X_j^M_average}
  \end{align}
  First, we show that the second term of \eqref{eq:square_X_j^M_average} converges to $0$ in $L^2$. For any $0\le r < s\le M$, the sequence $\{d_{j-r}d_{j-s}\}_{j=1}^{\infty}$ is a uniformly bounded martingale difference sequence with respect to $\{\mathcal{F}_{j-r}\}_{j=1}^{\infty}$, where we set $\mathcal{F}_{k} := \mathcal{F}_{0}$ if $k < 0$, and so
  \begin{equation}
    E\left[ \left| \frac{1}{n}\sum_{j=1}^{n} d_{j-r}d_{j-s} \right|^2 \right] = \frac{1}{n^2} \sum_{j=1}^{n} E[d_{j-r}^2 d_{j-s}^2] \le \frac{16}{n} \to 0 \quad \text{as $n\to \infty$}.
  \end{equation}
  For the first term of \eqref{eq:square_X_j^M_average}, we have
  \begin{align}
    E\left[ \left|\sum_{r=0}^{M} a_{r}^2 \frac{1}{n}\sum_{j=1}^{n} d_{j}^2 - \sum_{r=0}^{M} a_{r}^2 \frac{1}{n} \sum_{j=1}^{n-r} d_j^2\right| \right] &= E\left[\left|\frac{1}{n}\sum_{r=0}^{M} a_{r}^2 \sum_{j=n-r+1}^{n} d_{j}^2\right|\right]\\
    &\le \frac{4}{n}\sum_{r=0}^{M} ra_{r}^2
    \to 0 \quad \text{as $n\to \infty$}.
  \end{align}
  Thus, for any $M > 0$,
  \begin{equation}
    E\left[\left| \frac{1}{n} \sum_{j=1}^{n} |X_{j}^{(M)} |^2 - \sum_{r=0}^{M} a_{r}^2 \frac{1}{n}\sum_{j=1}^{n} d_{j}^2 \right|\right]\to 0 \quad \text{as $n\to \infty$},
  \end{equation}
  and hence it follows from \eqref{eq:X_j^M_kinnji} that
  \begin{equation}
    \lim_{M\to \infty}\limsup_{n\to \infty} E\left[\left|1 - \sum_{r=0}^{M} a_{r}^2 \frac{1}{n}\sum_{j=1}^{n} d_{j}^2 \right|\right] = 0.
  \end{equation}
  Since
  \begin{align}
    E\left[\left| \sum_{r=0}^{\infty} a_r^2 \frac{1}{n}\sum_{j=1}^{n}d_j^2 - \sum_{r=0}^{M} a_r^2 \frac{1}{n}\sum_{j=1}^{n}d_j^2 \right|\right] &\le \sum_{r=M+1}^{\infty} a_r^2 \frac{1}{n}\sum_{j=1}^{n} E[d_j^2]\\
    &\le 4\sum_{r=M+1}^{\infty} a_r^2,
  \end{align}
  we have
  \begin{equation}
   \limsup_{n\to \infty} E\left[\left|1 - \sum_{r=0}^{\infty} a_{r}^2 \frac{1}{n}\sum_{j=1}^{n} d_{j}^2 \right|\right] = 0,
  \end{equation}
  which implies
  \begin{equation}
    \frac{1}{n}\sum_{j=1}^{n} d_j^2 \plimit \left(\sum_{r=0}^{\infty} a_r^2\right)^{-1} =: v \in (0,\infty) \quad \text{as $n\to \infty$.}
  \end{equation}
  This completes the proof.
\end{proof}

To prove the remaining lemmas, we make use of the following inequality by Wendel \cite{Wendel1948NoteOT} for ratios of the gamma function.
\begin{lemma}[{Wendel \cite{Wendel1948NoteOT}}]\label{lemma:Wendel_ineq}
  For any $x > 0$ and any $s \in (0,1)$,
  \begin{equation}
    \left(\frac{x}{x+s}\right)^{1-s} \le \frac{\Gamma(x+s)}{x^s \Gamma(x)} \le 1.
  \end{equation}
\end{lemma}
\begin{proof}[Proof of Lemma \ref{lemma:FBM_Mean-square_approximation}]
  We first consider the summation of the coefficients represented by \eqref{eq:FBM_cnj_representation}.

By Wendel's inequality, we have
\begin{equation}
  (k-\gamma)k^{\gamma-1} \le \frac{\Gamma(k)}{\Gamma(k-\gamma)}\le (k-\gamma)^{\gamma} \le k^{\gamma},\label{eq:FBM_Gammak/Gammak-gamma_Wendel}
\end{equation}
and
\begin{equation}
  (k-j+\gamma)^{\gamma-1}
  \le \frac{\Gamma(k-j+\gamma)}{\Gamma(k-j+1)}\le (k-j)^{\gamma-1}
\end{equation}
for $k\ge j+1$.
Hence, it follows that
\begin{equation}
  0
  \le k^{\gamma} - \frac{\Gamma(k)}{\Gamma(k-\gamma)}
  \le k^{\gamma} - (k-\gamma)k^{\gamma-1} = \gamma k^{\gamma-1},
\end{equation}
and
\begin{align}
  0\le (k-j)^{\gamma-1} - \frac{\Gamma(k-j+\gamma)}{\Gamma(k-j+1)}
  &\le (k-j)^{\gamma-1} - (k-j+\gamma)^{\gamma-1}\\
  & = (1-\gamma) \int_{k-j}^{k-j+\gamma} u^{\gamma-2} du\\
  &\le (1-\gamma)\gamma(k-j)^{\gamma-2}.\label{eq:FBM_k-j_GammaRatio}
\end{align}
Using the equality
\begin{equation}
  ab-cd = a(b-d) + d(a-c),\label{eq:ab-cd_a_b-d_plus_d_a-c}
\end{equation}
and the subadditivity of the function $x\mapsto x^\gamma$,
we obtain
\begin{align}
  0
  &\le k^{\gamma}(k-j)^{\gamma-1} - \frac{\Gamma(k)\Gamma(k-j+\gamma)}{\Gamma(k-\gamma)\Gamma(k-j+1)}\\
  &= k^{\gamma}\left((k-j)^{\gamma-1} - \frac{\Gamma(k-j+\gamma)}{\Gamma(k-j+1)}\right)
  + \frac{\Gamma(k-j+\gamma)}{\Gamma(k-j+1)}\left(k^{\gamma} - \frac{\Gamma(k)}{\Gamma(k-\gamma)}\right)\\
  &\le (1-\gamma)\gamma k^{\gamma}(k-j)^{\gamma-2}
  + \gamma(k-j)^{\gamma-1}k^{\gamma-1}\\
  &\le (1-\gamma)\gamma (k-j)^{2\gamma-2}
  + (1-\gamma)\gamma j^{\gamma} (k-j)^{\gamma-2}
  + \gamma (k-j)^{2\gamma-2},\label{eq:FBM_Gamma_product_ratio}
\end{align}
and hence it holds that
\begin{align}
  \Biggl|
    \sum_{k=j+1}^{n} &\frac{\Gamma(k)\Gamma(k-j+\gamma)}{\Gamma(k-\gamma)\Gamma(k-j+1)}
    -
    \sum_{k=j+1}^{n} k^{\gamma} (k-j)^{\gamma-1}
  \Biggr|\\
  &\le (1-\gamma)\gamma\sum_{k=j+1}^{n} (k-j)^{2\gamma-2}
  + (1-\gamma)\gamma j^{\gamma}\sum_{k=j+1}^{n} (k-j)^{\gamma-2}\\
  &\quad+ \gamma \sum_{k=j+1}^{n} (k-j)^{2\gamma-2}\\
  &\le \gamma(2-\gamma)\zeta(2-2\gamma) + (1-\gamma)\gamma\zeta(2-\gamma)\cdot j^{\gamma}\\
  &\le 2\zeta(2)(1+j^{\gamma})\le 4(1+j^{\gamma})
\end{align}
since $2-2\gamma, 2-\gamma > 1$, where $\zeta(s)$ is the Riemann zeta function.
Using \eqref{eq:ab-cd_a_b-d_plus_d_a-c} with
\begin{align}
  a&=\frac{\Gamma(j-\gamma)}{n^{-\gamma}\Gamma(j)},&
  b&=\frac{1}{n^{2\gamma}}\sum_{k=j+1}^{\floor{nt}} \frac{\Gamma(k)\Gamma(k-j+\gamma)}{\Gamma(k-\gamma)\Gamma(k-j+1)},\\
  c&=\left(\frac{j}{n}\right)^{-\gamma},&
  d&=\frac{1}{n^{2\gamma}}\sum_{k=j+1}^{\floor{nt}} k^{\gamma} (k-j)^{\gamma-1},
\end{align}
we obtain
\begin{align}
  \Biggl|
    \frac{\Gamma(\gamma)(c_{\floor{nt}, j} - 1)}{n^{\gamma}}
    &-
    \left(\frac{j}{n}\right)^{-\gamma}\cdot\frac{1}{n}\sum_{k=j+1}^{\floor{nt}} \left(\frac{k}{n}\right)^{\gamma}\left(\frac{k-j}{n}\right)^{\gamma-1}
  \Biggr|\\
  &\le
  \frac{\gamma\Gamma(j-\gamma)}{\Gamma(j)}
  \cdot \frac{4(1+j^{\gamma})}{n^{\gamma}}
  + \frac{n^{\gamma}}{\gamma} \left|\frac{\Gamma(j-\gamma)}{\Gamma(j)} - j^{-\gamma}\right|
\end{align}
for any $t\in (0, 1]$ since
\begin{equation}
  \left|\sum_{k=j+1}^{\floor{nt}} k^{\gamma} (k-j)^{\gamma-1}\right| \le n^{\gamma} \sum_{k=1}^{n} k^{\gamma-1} \le n^{\gamma} \sum_{k=1}^{n} \int_{k-1}^{k} u^{\gamma-1}du\le \frac{n^{2\gamma}}{\gamma},
\end{equation}
and so it follows that
\begin{equation}
  \frac{1}{n}\sum_{j=1}^{n}\Biggl|
    \frac{\Gamma(\gamma)c_{\floor{nt}, j}}{n^{\gamma}}
    -
    \left(\frac{j}{n}\right)^{-\gamma}\cdot\frac{1}{n}\sum_{k=j+1}^{\floor{nt}} \left(\frac{k}{n}\right)^{\gamma}\left(\frac{k-j}{n}\right)^{\gamma-1}
  \Biggr|^{2} = O(n^{2\gamma-1})
\end{equation}
as $n\to \infty$.
Finally we shall show
\begin{equation}
  \frac{1}{n}\sum_{j=1}^{n}
  \Biggl|
    \frac{1}{n}\sum_{k=j+1}^{\floor{nt}} \left(\frac{k}{n}\right)^{\gamma}\left(\frac{k-j}{n}\right)^{\gamma-1}
    -
    \int_{j/n}^{t} u^{\gamma} (u-j/n)^{\gamma-1}du
  \Biggr|^{2}
  \to 0.\label{eq:FBM_MS_approximation_sum-integral_error}
\end{equation}
Put
\begin{equation}
  f(u) := u^{\gamma} \left(u - \frac{j}{n}\right)^{\gamma-1}\quad \text{for $\displaystyle u\in \left(\frac{j}{n}, 1\right]$}.
\end{equation}
We notice that $f$ is strictly positive on $(j/n, 1]$, and decreasing since the derivative $f'$ satisfies
\begin{equation}
  f'(u) = u^{\gamma-1}\left(u - \frac{j}{n}\right)^{\gamma-2}\left((2\gamma-1) u - \frac{\gamma j}{n}\right) < 0.
\end{equation}
By the monotonicity of $f$,
\begin{align}
  \frac{1}{n}\sum_{k=j+1}^{\floor{nt}} f\left(\frac{k}{n}\right)
  &\le
  \frac{1}{n}\sum_{k=j+1}^{\floor{nt}} n \int_{(k-1)/n}^{k/n} f(u)du
  =
  \int_{j/n}^{\floor{nt}/n} f(u)du\\
  &\le \int_{j/n}^{t} f(u)du.
\end{align}
On the other hand, using $t - \floor{nt}/n \le 1/n$, we obtain
\begin{align}
  \int_{j/n}^{t} f(u)du
  &=
  \int_{j/n}^{(j+1)/n} f(u)du
  + \sum_{k=j+1}^{\floor{nt}-1}\int_{k/n}^{(k+1)/n} f(u)du
  + \int_{\floor{nt}/n}^{t} f(u)du\\
  &\le
  \int_{j/n}^{(j+1)/n} f(u)du
  + \frac{1}{n} \sum_{k=j+1}^{\floor{nt}-1} f\left(\frac{k}{n}\right)
  + f\left(\frac{\floor{nt}}{n}\right)\left(t - \frac{\floor{nt}}{n}\right)\\
  &\le
  \int_{j/n}^{(j+1)/n} f(u)du
  + \frac{1}{n} \sum_{k=j+1}^{\floor{nt}} f\left(\frac{k}{n}\right).
\end{align}
Noting that
\begin{equation}
  \int_{j/n}^{(j+1)/n} f(u) du \le \left(\frac{j+1}{n}\right)^{\gamma} \int_{j/n}^{(j+1)/n} \left(u - \frac{j}{n}\right)^{\gamma-1}du = \frac{(1+j)^{\gamma}}{\gamma n^{2\gamma}},
\end{equation}
we have
\begin{equation}
  0\le
  \int_{j/n}^{t} f(u)du
  -
  \frac{1}{n} \sum_{k=j+1}^{\floor{nt}} f\left(\frac{k}{n}\right)
  \le
  \frac{(1+j)^{\gamma}}{\gamma n^{2\gamma}},
\end{equation}
which proves \eqref{eq:FBM_MS_approximation_sum-integral_error}, and Lemma \ref{lemma:FBM_Mean-square_approximation}.
\end{proof}

\begin{proof}[Proof of Lemma \ref{lemma:FBM_Tightness_condition}]
  We fix $0 < s < t \le 1$.
  Recall that $H = \gamma+1/2$.
  We shall show that there exists a positive constant $A_{H}$ depending only on $H$ such that
  \begin{equation}
    0
    \le
    \frac{c_{\floor{nt}, j} - c_{\floor{ns}, j}}{n^{\gamma}}
    \le
    A_{H} n\int_{(j-1)/n}^{j/n} \left[K_{H}\left(\frac{\floor{nt}}{n}, u\right) - K_{H}\left(\frac{\floor{ns}}{n}, u\right)\right] du.\label{eq:FBM_coefficients_mesh_inequality}
  \end{equation}
  The left inequality is obvious, and so we focus on the right inequality.
  By \eqref{eq:FBM_cnj_representation}, \eqref{eq:FBM_Gammak/Gammak-gamma_Wendel} and \eqref{eq:FBM_Gamma_product_ratio},
  \begin{equation}
    c_{k, j} - c_{k-1, j}
    \le
    \frac{j^{-\gamma} k^{\gamma} (k-j)^{\gamma-1}}{(1-\gamma)\Gamma(\gamma)}
  \end{equation}
  for $k\ge j+1$.
  By \eqref{eq:FBM_kernel_H_bigger_1/2}, for $k\ge j+1$ and $\displaystyle u\in \left[\frac{j-1}{n}, \frac{j}{n}\right]$,
  \begin{equation}
    K_{H}\left(\frac{k}{n}, u\right) - K_{H}\left(\frac{k-1}{n}, u\right) = c_{H}\gamma u^{-\gamma}\int_{(k-1)/n}^{k/n} v^{\gamma}(v-u)^{\gamma-1}dv.
  \end{equation}
  Since the function $v\mapsto v^{\gamma}(v-u)^{\gamma-1}$ is decreasing and $k-j+1 \le 2(k-j)$, we obtain
  \begin{align}
    u^{-\gamma}\int_{(k-1)/n}^{k/n} v^{\gamma}(v-u)^{\gamma-1}dv
    &\ge
    \left(\frac{j}{n}\right)^{-\gamma}\cdot \frac{1}{n}\left(\frac{k}{n}\right)^{\gamma} \left(\frac{k}{n} - u\right)^{\gamma-1}\\
    &\ge
    j^{-\gamma}k^{\gamma} (k-j+1)^{\gamma-1} n^{-\gamma}\\
    &\ge
    2^{\gamma-1} j^{-\gamma}k^{\gamma} (k-j)^{\gamma-1} n^{-\gamma},
  \end{align}
  and so
  \begin{align}
    \frac{c_{k, j} - c_{k-1, j}}{n^{\gamma}}
    &\le
    \frac{j^{-\gamma}k^{\gamma} (k-j)^{\gamma-1} n^{-\gamma}}{(1-\gamma)\Gamma(\gamma)}\\
    &\le A_{H}
    n \int_{(j-1)/n}^{j/n} \left[K_{H}\left(\frac{k}{n}, u\right) - K_{H}\left(\frac{k-1}{n}, u\right)\right]du,
  \end{align}
  where $\displaystyle A_{H} := \frac{2^{1-\gamma}}{c_{H}\Gamma(\gamma+1)(1-\gamma)}.$
  For $k=j$, noting that
  \begin{equation}
    n\int_{(j-1)/n}^{j/n} K_{H}\left(\frac{j}{n}, u\right) du
    \ge
    c_{H} n\int_{(j-1)/n}^{j/n} \left(\frac{j}{n} - u\right)^{\gamma} du
    =\frac{c_{H}}{1+\gamma} n^{-\gamma},
  \end{equation}
  we have
  \begin{equation}
    \frac{c_{j, j} - c_{j-1, j}}{n^{\gamma}}
    \le
    n \int_{(j-1)/n}^{j/n} \left[K_{H}\left(\frac{j}{n}, u\right) - K_{H}\left(\frac{j-1}{n}, u\right)\right]du.
  \end{equation}
  By telescoping,
  \begin{align}
    \frac{c_{\floor{nt}, j} - c_{\floor{ns}, j}}{n^{\gamma}}
    &=
    \frac{1}{n^{\gamma}}\sum_{k=\floor{ns}+1}^{\floor{nt}} (c_{k, j} - c_{k-1, j})\\
    &\le
    A_{H} n\int_{(j-1)/n}^{j/n} \left[K_{H}\left(\frac{\floor{nt}}{n}, u\right) - K_{H}\left(\frac{\floor{ns}}{n}, u\right)\right] du.
  \end{align}
  Finally, we obtain, by \eqref{eq:FBM_coefficients_mesh_inequality} and the Cauchy--Schwarz inequality,
  \begin{align}
    \frac{1}{n^{2H}} &\sum_{j=1}^{n} (c_{\floor{nt}, j} - c_{\floor{ns}, j})^{2}
    =
    \frac{1}{n} \sum_{j=1}^{n} \left(\frac{c_{\floor{nt}, j} - c_{\floor{ns}, j}}{n^{\gamma}}\right)^{2}\\
    &\le
    A_{H}^{2} \frac{1}{n}\sum_{j=1}^{n} n^{2} \left(\int_{(j-1)/n}^{j/n} \left[K_{H}\left(\frac{\floor{nt}}{n}, u\right) - K_{H}\left(\frac{\floor{ns}}{n}, u\right)\right] du\right)^{2}\\
    &\le
    A_{H}^{2} \frac{1}{n} \sum_{j=1}^{n} n \int_{(j-1)/n}^{j/n} \left[K_{H}\left(\frac{\floor{nt}}{n}, u\right) - K_{H}\left(\frac{\floor{ns}}{n}, u\right)\right]^{2} du\\
    &=
    A_{H}^{2} \int_{0}^{1} \left[K_{H}\left(\frac{\floor{nt}}{n}, u\right) - K_{H}\left(\frac{\floor{ns}}{n}, u\right)\right]^{2} du\\
    &=
    A_{H}^{2} E\left[\left(Z^{H}\left(\frac{\floor{nt}}{n}\right) -  Z^{H}\left(\frac{\floor{ns}}{n}\right)\right)^{2}\right]\\
    &= A_{H}^{2} \left|\frac{\floor{nt} - \floor{ns}}{n}\right|^{2H},
  \end{align}
  which completes the proof.
\end{proof}

\section{Proof of Theorem \ref{thm:RLfractionalFCLT}}
\label{sec:ProofofRLFBM}
The proof is quite similar to that of Theorem \ref{thm:fractionalFCLT}, so we only point out the differences.
The target kernel is
\begin{equation}
  K_{H}(t, s) := \indicator_{\{t\ge s\}}(2H)^{1/2}(t-s)^{H-1/2}.
\end{equation}
The following estimate is an analogue of Proposition \ref{prop:FBM_kernel_bound}.
\begin{proposition}
  For all $H\in (1/2, 1)$ and all $0\le s < t < t' \le 1$,
  \begin{equation}
    |K_{H}(t', s) - K_{H}(t, s) | \le (2H)^{1/2} |t'-t|^{H-1/2},\label{eq:RLFBM_kernel_diff_bound}
  \end{equation}
  and
  \begin{equation}
    K_{H}(t, s) \le (2H)^{1/2} (1-s)^{H-1/2}.\label{eq:RLFBM_kernel_bound}
  \end{equation}
\end{proposition}
\begin{proof}
  By the inequality
  \begin{equation}
    |x^{\alpha} - y^{\alpha}|
    \le
    |x-y|^{\alpha}
  \end{equation}
  for all $x, y\ge 0$ and all $\alpha \in (0,1)$,
  \begin{align}
    |K_{H}(t', s) - K_{H}(t, s) |
    &\le
    (2H)^{1/2} \left|(t'-s)^{H-1/2} - (t-s)^{H-1/2}\right|\\
    &\le
    (2H)^{1/2} |t'-t|^{H-1/2}.
  \end{align}
  Equation \eqref{eq:RLFBM_kernel_bound} follows from the fact that $(t-s)^{H-1/2} \le (1-s)^{H-1/2}$.
  This completes the proof.
\end{proof}
Let $H := \gamma + 1/2$ for a fixed $\gamma \in (0, 1/2)$.
\begin{lemma}[{Expression of the coefficients}]
  \label{lemma:RLFBM_explicit_representation_of_c_nm}
  For each $1\le j\le n$, we have
  \begin{equation}
    c_{n, j}
    =
    \frac{\Gamma(n-j+\gamma+1)}{\Gamma(\gamma+1)\Gamma(n-j+1)}.\label{eq:RLFBM_cnj_representation}
  \end{equation}
\end{lemma}
\begin{proof}
  Replacing all the appearances of $\{\mu_{n}\}_{n\ge 1}$ with $1$, we obtain
  \begin{equation}
    c_{n, j}
    =
    \sum_{k=j}^{n}\frac{\Gamma(k-j+\gamma)}{\Gamma(\gamma)\Gamma(k-j+1)}.
  \end{equation}
  We remark that the relation \eqref{eq:FBM_nu_k_GeneratingFunction} still holds.
  The above summation can be simplified to
  \begin{equation}
    c_{n, j}
    =
    \frac{\Gamma(n-j+\gamma+1)}{\Gamma(\gamma+1)\Gamma(n-j+1)}.
  \end{equation}
\end{proof}
 
\begin{lemma}[Infinitesimality condition]
  \label{lemma:RLFBM_infinitesimal_condition}
  We have
  \begin{equation}
    \max_{1\le m\le n} \max_{1\le j\le m} |c_{m, j}| = O(n^{\gamma}) \quad \text{as $n\to \infty$}.
  \end{equation}
\end{lemma}
\begin{proof}
  Writing
  \begin{equation}
    \psi_{n} = \frac{\Gamma(n+\gamma+1)}{\Gamma(\gamma+1)\Gamma(n+1)},
  \end{equation}
  we find that $\{\psi_{n}\}_{n\ge 1}$ is increasing, and so
  \begin{equation}
    \max_{1\le m\le n} \max_{1\le j\le m} |c_{m, j}| = O(\psi_{n}) = O(n^{\gamma})
  \end{equation}
  as $n$ tends to infinity by Stirling's formula for the gamma function.
\end{proof}

\begin{lemma}[Weak law of large numbers for the predictable quadratic variation]
  \label{lemma:RLFBM_WLLN_for_predictable_quadratic_variation}
  There exists a deterministic positive constant $v > 0$ such that
  \begin{equation}
    \frac{1}{n} \sum_{j=1}^{n} E[d_{j}^2 \mid \mathcal{F}_{j-1}] \plimit v \quad \text{as $n\to \infty$}.
  \end{equation}
\end{lemma}
\begin{proof}
  It follows from the same calculation as that used to obtain \eqref{eq:FBM_X_n_martingale_representation} that
  \begin{equation}
    X_{n} - E[X_{n}] = \sum_{r=0}^{n-1} a_{r} d_{n-r}.
  \end{equation}
  Replacing all the appearances of $\{\mu_{n}\}_{n\ge 1}$ with $1$, we can prove Lemma \ref{lemma:RLFBM_WLLN_for_predictable_quadratic_variation} in the same way as Lemma \ref{lemma:FBM_WLLN_for_predictable_quadratic_variation}.
\end{proof}

\begin{lemma}[Mean-square approximation of the kernel]
  \label{lemma:RLFBM_Mean-square_approximation}
  For any $t\in (0,1]$,
  \begin{equation}
    \frac{1}{n}\sum_{j=1}^{n} \left| \frac{(2\gamma+1)^{1/2}\Gamma(\gamma+1)}{n^{\gamma}} c_{\floor{nt}, j} - K_{H}\left(t, \frac{j}{n}\right) \right|^2 \to 0\quad \text{as $n\to \infty$}.
  \end{equation}
\end{lemma}
\begin{proof}
  By \eqref{eq:FBM_k-j_GammaRatio},
  \begin{equation}
    \left|(n-j)^{\gamma} - \frac{\Gamma(n-j+\gamma+1)}{\Gamma(n-j+1)}\right|
    \le
    (1-\gamma)\gamma(n-j+\gamma)(n-j)^{\gamma-2}
    +
    \gamma (n-j)^{\gamma-1}.
  \end{equation}
  Hence,
  \begin{equation}
    \sum_{j=1}^{\floor{nt}}\left|\left(\frac{\floor{nt}}{n} - \frac{j}{n}\right)^{\gamma} - \frac{\Gamma(\floor{nt}-j+\gamma+1)}{n^{\gamma}\Gamma(\floor{nt}-j+1)}\right|^{2}
    =
    O(1) \quad \text{as $n\to \infty$},
  \end{equation}
  and so
  \begin{equation}
    \frac{1}{n}\sum_{j=1}^{n} \left| \frac{(2\gamma+1)^{1/2}\Gamma(\gamma+1)}{n^{\gamma}} c_{\floor{nt}, j} - K_{H}\left(\frac{\floor{nt}}{n}, \frac{j}{n}\right) \right|^2 \to 0.
  \end{equation}
  The desired result follows from \eqref{eq:RLFBM_kernel_diff_bound}.
\end{proof}

\begin{lemma}[Tightness condition]
  \label{lemma:RLFBM_Tightness_condition}
  There exists a positive constant $A > 0$ such that
  \begin{equation}
    \frac{1}{n^{2H}} \sum_{j=1}^{n} (c_{\floor{nt}, j} - c_{\floor{ns}, j})^2 \le A \left|\frac{\floor{nt} - \floor{ns}}{n}\right|^{2H}
  \end{equation}
  for any $s, t\in [0,1]$, and any $n\ge 1$.
\end{lemma}
\begin{proof}
  We prove the inequality corresponding to \eqref{eq:FBM_coefficients_mesh_inequality} in the present setting.
  By Wendel's inequality,
  \begin{equation}
    c_{k, j} - c_{k-1, j}
    \le
    \frac{\gamma}{\Gamma(\gamma+1)} (k-j)^{\gamma-1}.
  \end{equation}
  For $k\ge j+1$ and $\displaystyle u\in \left[\frac{j-1}{n}, \frac{j}{n}\right]$,
  \begin{align}
    K_{H}\left(\frac{k}{n}, u\right) - K_{H}\left(\frac{k-1}{n}, u\right)
    &=
    \gamma(2H)^{1/2}\int_{(k-1)/n}^{k/n} (v-u)^{\gamma-1} dv\\
    &\ge
    2^{\gamma-1}\gamma (2H)^{1/2} (k-j)^{\gamma-1} n^{-\gamma}.
  \end{align}
  Hence, letting $\displaystyle A_{H}:= \frac{2^{1-\gamma}}{\Gamma(\gamma+1)(2H)^{1/2}}$, we obtain the inequality corresponding to \eqref{eq:FBM_coefficients_mesh_inequality}.

  By the independence of the first term and the second term in \eqref{eq:MVFBM_representation}, there exists a positive constant $C_{H}$ depending only on $H$ such that
  \begin{equation}
    E[|Z_{\RiemannLiouville}^{H} (t) - Z_{\RiemannLiouville}^{H} (s)|^{2}]
    \le
    C_{H} E[|Z^{H}(t) - Z^{H} (s) |^{2}]
    =
    C_{H} |t-s|^{2H}
  \end{equation}
  for all $0 < s < t \le 1$,
  which proves Lemma \ref{lemma:RLFBM_Tightness_condition}.
\end{proof}

\begin{proof}[Proof of Theorem \ref{thm:RLfractionalFCLT}]
  By Lemmas \ref{lemma:RLFBM_infinitesimal_condition} and \ref{lemma:RLFBM_Tightness_condition}, it is sufficient to show the convergence of the covariance.

  Let $C_{H} := (2\gamma+1)^{1/2}\Gamma(\gamma+1)$.
  The desired result follows by the same argument as that used to derive \eqref{eq:FBM_convergence_of_the_covariance} in Section \ref{sec:proof_FBM} (the proof of Theorem \ref{thm:fractionalFCLT}), with \eqref{eq:RLFBM_kernel_bound}, and Lemmas \ref{lemma:RLFBM_Mean-square_approximation} and \ref{lemma:RLFBM_WLLN_for_predictable_quadratic_variation} in place of \eqref{eq:FBM_kernel_bound}, and Lemmas \ref{lemma:FBM_Mean-square_approximation} and \ref{lemma:FBM_WLLN_for_predictable_quadratic_variation}, respectively.
\end{proof}

\section{Outline of the proof of Corollary \ref{cor:amnesic_dynamic_ERW}}\label{sec:proof_amnesic_dynamic_ERW}
A strategy of the proof is similar to that of Theorem \ref{thm:fractionalFCLT}, so in this section, we provide the outline of the proof, and the complete proof is deferred to the appendix.

Note that the kernel is represented as
\begin{equation}
  K(t, s)
  =
  \indicator_{ \{t\ge s\} }\left(\left(\frac{t}{s}\right)^{\delta} + \beta s^{-\delta}\int_{s}^{t} u^{\delta-1} du\right),\label{eq:AmnesicDynamicERW_Kernel}
\end{equation}
where $\delta := \alpha(\beta+1) - \beta$.
We first provide an estimation of the kernel, which is an analogue of Proposition \ref{prop:FBM_kernel_bound}.
\begin{proposition}
  \label{prop:Amnesic_dynamic_ERW_kernel_bound}
  For all $0 < s < t < t' \le 1$, and all $\max\{0, \delta\} < \rho < 1/2$,
  \begin{equation}
    |K(t', s) - K(t, s)|
    \le
    |\delta+\beta|s^{-\delta}t^{\delta-1} |t' - t|,\label{eq:ADERW_KernelDiff}
  \end{equation}
  and
  \begin{equation}
    K(t, s)\le \left(1 + \frac{\beta}{\rho}\right)\left(\frac{t}{s}\right)^{\rho}.\label{eq:ADERW_KernelUpperBound}
  \end{equation}
\end{proposition}
\begin{proof}
  By \eqref{eq:AmnesicDynamicERW_Kernel},
  \begin{align}
    K(t', s) - K(t, s)
    &=
    s^{-\delta}(t'^{\delta} - t^{\delta})
    +
    \beta s^{-\delta} \int_{t}^{t'} u^{\delta -1 }du\\
    &= (\delta + \beta) s^{-\delta} \int_{t}^{t'} u^{\delta -1 }du,
  \end{align}
  and so we obtain \eqref{eq:ADERW_KernelDiff} since the function $u\mapsto u^{\delta-1}$ is decreasing.
  Moreover, noting $(t/s)^{\delta} \le (t/s)^{\rho}$ since $t/s \ge 1$,
  we have
  \begin{align}
    K(t, s)
    &\le
    \left(\frac{t}{s}\right)^{\rho}
    +
    \beta s^{-\rho}\int_{s}^{t} u^{\rho-1}du
    \le
    \left(\frac{t}{s}\right)^{\rho} + \frac{\beta}{\rho}\left[\left(\frac{t}{s}\right)^{\rho} - 1\right]\\
    &\le
    \left(1 + \frac{\beta}{\rho}\right) \left(\frac{t}{s}\right)^{\rho},
  \end{align}
  which completes the proof.
\end{proof}
In order to prove Corollary \ref{cor:amnesic_dynamic_ERW}, it is sufficient to show the following four lemmas.
\begin{lemma}[Infinitesimality condition]
  \label{lemma:ADERW_Infinitesimality}
  We have
  \begin{equation}
    \max_{1\le m\le n} \max_{1\le j\le m} |c_{m, j}| = o(n^{1/2}) \quad \text{as $n\to \infty$}.
  \end{equation}
\end{lemma}

\begin{lemma}[$L^1$ law of large numbers for the predictable quadratic variation]
  \label{lemma:ADERW_WLLN_QuadraticVariation}
  We have
  \begin{equation}
    E[d_{n}^2 \mid \mathcal{F}_{n-1}] \to 1-\varepsilon^2 \quad\text{as $n\to \infty$\quad in $L^{1}$,}
  \end{equation}
  and hence
  \begin{equation}
    \frac{1}{n} \sum_{j=1}^{n} E[d_{j}^2 \mid \mathcal{F}_{j-1}] \to 1-\varepsilon^2 \quad \text{as $n\to \infty$\quad in $L^{1}$.}
  \end{equation}
\end{lemma}

\begin{lemma}[Mean-square approximation of the kernel]
  \label{lemma:amnesic_dynamic_ERW_Mean-square_approximation}
  For any $t\in (0,1]$,
  \begin{equation}
    \frac{1}{n}\sum_{j=1}^{n} \left|c_{\floor{nt}, j} - K\left(t, \frac{j}{n}\right)\right|^{2} \to 0 \quad \text{as $n\to \infty$.}
  \end{equation}
\end{lemma}

\begin{lemma}[Tightness condition]
  \label{lemma:amnesic_dynamic_ERW_tightness}
  There exists a positive constant $A$ such that
  \begin{equation}
    \frac{1}{n}\sum_{j=1}^{n} (c_{\floor{nt}, j} - c_{\floor{ns}, j})^{2} \le A\left| \frac{\floor{nt} - \floor{ns}}{n} \right|
  \end{equation}
  for any $s, t\in [0,1]$, and any $n\ge 1$.
\end{lemma}

The proofs of the above four Lemmas are given in the appendix.
We now prove Corollary \ref{cor:amnesic_dynamic_ERW}.
\begin{proof}[Proof of Corollary \ref{cor:amnesic_dynamic_ERW}]
  By Lemmas \ref{lemma:ADERW_Infinitesimality} and \ref{lemma:amnesic_dynamic_ERW_tightness}, it is sufficient to check the convergence of covariance.

  Using \eqref{eq:ab-cd_a_b-d_plus_b_a-c_minus_a-c_b-d} and the Cauchy--Schwarz inequality, we have, with probability one,
  \begin{align}
    \Biggl|
      &\frac{1}{n}\sum_{j=1}^{n}
      \Biggl(c_{\floor{ns}, j}c_{\floor{nt}, j} - K\left(s,\frac{j}{n}\right)K\left(t,\frac{j}{n}\right) \Biggr) E[d_{j}^2 \mid \mathcal{F}_{j-1}]
      \Biggr|\\
    &\le
    \left(\frac{1}{n} \sum_{j=1}^{n} \left| c_{\floor{nt}, j} \right|^{2}\right)^{1/2}
    \left(\frac{1}{n} \sum_{j=1}^{n} \left| c_{\floor{ns}, j} - K\left(s,\frac{j}{n}\right)\right|^{2} \right)^{1/2}\\
    &+
    \left(\frac{1}{n}\sum_{j=1}^{n} \left|c_{\floor{ns}, j} \right|^{2} \right)^{1/2}
    \left(\frac{1}{n} \sum_{j=1}^{n}\left|c_{\floor{nt}, j} - K\left(t,\frac{j}{n}\right)\right|^{2} \right)^{1/2}\\
    &+
    \Biggl(\frac{1}{n} \sum_{j=1}^{n}\left| c_{\floor{ns}, j} - K\left(s,\frac{j}{n}\right)\right|^{2} \Biggr)^{1/2}
    \Biggl(\frac{1}{n} \sum_{j=1}^{n}\left|c_{\floor{nt}, j} - K\left(t,\frac{j}{n}\right)\right|^{2} \Biggr)^{1/2}\label{eq:ADERW_coefficients_l2-approximation}
  \end{align}
  since $0\le E[d_{j}^2 \mid \mathcal{F}_{j-1}] \le 1$ almost surely.
  The desired result follows by the same argument as that used to derive \eqref{eq:FBM_convergence_of_the_covariance} in Section \ref{sec:proof_FBM} (the proof of Theorem \ref{thm:fractionalFCLT}), with \eqref{eq:ADERW_KernelUpperBound}, and Lemmas \ref{lemma:amnesic_dynamic_ERW_Mean-square_approximation} and \ref{lemma:ADERW_WLLN_QuadraticVariation} in place of \eqref{eq:FBM_kernel_bound}, and Lemmas \ref{lemma:FBM_Mean-square_approximation} and \ref{lemma:FBM_WLLN_for_predictable_quadratic_variation}, respectively.
\end{proof}

\section*{Acknowledgements}
I am grateful to my supervisor Masato Takei for helpful discussions and his valuable comments.
This work was supported by JST SPRING, Japan Grant Number JPMJSP2178.

\appendix

\section{Riemann sum approximations with random weights}\label{sec:appendix_Riemann-sum_approx}
We frequently use the following Riemann sum approximation. Recall that the symbol $\plimit$ denotes convergence in probability.
\begin{proposition}\label{prop:appendix_weighted_Riemann_summation}
  Let $\{\xi_{n}\}_{n\ge 1}$ be a uniformly bounded sequence of random variables on a probability space $(\Omega, \mathcal{F}, P)$ satisfying
  \begin{equation}
    \frac{1}{n}\sum_{i=1}^{n} \xi_{i} \plimit \xi \quad \text{as $n\to \infty$}\label{eq:appendix_weight_Cesaro_limit}
  \end{equation}
  for some random variable $\xi$. Suppose that $f\colon [0,1] \to \reals$ is continuous on $[0,t]$ for fixed $t\in (0, 1]$. Then,
  \begin{equation}
    \frac{1}{n}\sum_{i=1}^{\floor{nt}} f\left(\frac{i}{n}\right)\xi_{i} \plimit \xi\int_{0}^{t} f(x)dx\quad \text{as $n\to \infty$.}\label{eq:appendix_weighted_Riemann_summation}
  \end{equation}
\end{proposition}
\begin{proof}
  Fix $t\in (0,1]$.
  By the uniform boundedness of $\{\xi_{n}\}_{n\ge 1}$, we can choose a positive constant $M>0$ such that
  \begin{equation}
    \sup_{n \ge 1} |\xi_{n}| \le M \quad \text{a.s.}\label{eq:appendix_uniformly_bounded}
  \end{equation}
  Let $S_0 := 0$, $\displaystyle S_n := \sum_{i=1}^{n} \xi_{i}$. Since
  \begin{equation}
    \sup_{s\in \reals} \left|\frac{\floor{ns}}{n} - s\right|
    \to
    0 \quad \text{as $n\to \infty$},
  \end{equation}
  we have
  \begin{equation}
    \frac{1}{n}S_{\floor{ns}}
    \plimit
    s\xi \quad \text{as $n\to \infty$} \label{eq:appendix_sum_conv_in_prob}
  \end{equation}
  for any $s\in [0,1]$.
  Fix $\varepsilon > 0$.
  Since $f$ is continuous (and is also uniformly continuous on $[0,t]$), there exists a step function $g\colon [0,t]\to \reals$ such that
  \begin{equation}
    \sup_{x\in [0,t]} |f(x) - g(x) | < \varepsilon.\label{eq:appendix_conti_step_function_approximation}
  \end{equation}
  For $x\in (0, t]$, we write
  \begin{equation}
    g(x)
    =
    \sum_{i=1}^{m} c_{i} \indicator_{(t_{i-1}, t_{i}]}(x)
  \end{equation}
  for some $\{c_i\colon 1\le i\le m\}$ and $0 = t_0\le t_1 < \dots < t_{m-1} <  t_{m}= t$, and set $g(0) = f(0)$. For $g$,
  \begin{align}
    \frac{1}{n} \sum_{i=1}^{\floor{nt}} g\left(\frac{i}{n}\right) \xi_{i}
    &=
    \frac{1}{n} \sum_{i=1}^{\floor{nt}}\xi_{i} \sum_{j=1}^{m} c_{j} \indicator_{(t_{j-1}, t_{j}]}\left(\frac{i}{n}\right)\\
    &=
    \frac{1}{n} \sum_{j=1}^{m} c_{j} \sum_{i = \floor{nt_{j-1}}+1}^{\floor{nt_{j}}} \xi_{i}\\
    &=
    \sum_{j=1}^{m} c_j \left( \frac{S_{\floor{nt_j}}}{n} - \frac{S_{\floor{nt_{j-1}}}}{n} \right),
  \end{align}
  and so, by \eqref{eq:appendix_sum_conv_in_prob},
  \begin{align}
    \frac{1}{n}\sum_{i=1}^{\floor{nt}}
    g\left(\frac{i}{n}\right)\xi_i
    &\plimit
    \xi\sum_{j=1}^{m}c_j(t_j-t_{j-1})
    =
    \xi\int_{0}^{t} g(x)dx \quad \text{as $n\to \infty$}.\label{eq:appendix_step_function_integral_approximation}
  \end{align}
  By the triangle inequality,
  \begin{align}
    \left| \frac{1}{n} \sum_{i=1}^{\floor{nt}} f\left(\frac{i}{n}\right)\xi_{i} - \xi\int_{0}^{t} f(x)dx\right|
    &\le \left| \frac{1}{n} \sum_{i=1}^{\floor{nt}} f\left(\frac{i}{n}\right)\xi_{i} - \frac{1}{n} \sum_{i=1}^{\floor{nt}} g\left(\frac{i}{n}\right)\xi_{i}\right|\\
    &\quad + \left| \frac{1}{n} \sum_{i=1}^{\floor{nt}} g\left(\frac{i}{n}\right)\xi_{i} - \xi\int_{0}^{t} g(x)dx\right|\\
    &\quad + |\xi|\cdot \left|\int_{0}^{t} g(x)dx - \int_{0}^{t} f(x)dx \right|.\label{eq:appendix_triangle_ineq}
  \end{align}
  In the right-hand side of \eqref{eq:appendix_triangle_ineq}, the first term is bounded by $\varepsilon M$ via \eqref{eq:appendix_conti_step_function_approximation} and \eqref{eq:appendix_uniformly_bounded}, the second term converges in probability to $0$ by \eqref{eq:appendix_step_function_integral_approximation}, and the third term is bounded by $\varepsilon |\xi|$.
  
  Thus, for any $\delta > 0$,
  \begin{align}
    \limsup_{n\to \infty} P &\left( \left| \frac{1}{n} \sum_{i=1}^{\floor{nt}} f\left(\frac{i}{n}\right)\xi_{i} - \xi\int_{0}^{t} f(x)dx\right| > \delta\right)\\
    &\le \limsup_{n\to \infty} P\left( \varepsilon\left( M + |\xi|\right) > \frac{\delta}{2} \right),
  \end{align}
  and so letting $\varepsilon \downarrow 0$, we obtain
  \begin{equation}
    \limsup_{n\to \infty} P \left( \left| \frac{1}{n} \sum_{i=1}^{\floor{nt}} f\left(\frac{i}{n}\right)\xi_{i} - \xi\int_{0}^{t} f(x)dx\right| > \delta\right) = 0,
  \end{equation}
  which completes the proof.
\end{proof}
Proposition \ref{prop:appendix_weighted_Riemann_summation} can be extended to the case where $f$ has a singularity at the origin.
\begin{proposition}\label{prop:appendix_weighted_Riemann_summation_unbounded_function}
  Let $\{\xi_{n}\}_{n\ge 1}$ be a uniformly bounded sequence of random variables on a probability space $(\Omega, \mathcal{F}, P)$ satisfying \eqref{eq:appendix_weight_Cesaro_limit}.
  Suppose that $f\colon (0,1]\to \reals$ is continuous on $(0,t]$ for fixed $t\in (0, 1]$, and that there exists a non-increasing function $h\colon (0,1] \to [0,\infty)$ such that
  \begin{equation}
    |f(x)| \le h(x)\quad \text{for all $x\in (0,1]$}
  \end{equation}
  and $\displaystyle \int_{0}^{1} h(x) dx < +\infty$. Then, \eqref{eq:appendix_weighted_Riemann_summation} holds.
\end{proposition}
\begin{proof}
  We use the same notation as in the proof of Proposition \ref{prop:appendix_weighted_Riemann_summation}.

    Fix $\delta\in(0,t)$, and define $f_\delta\colon[0,1]\to\reals$ by
  \begin{equation}
    f_\delta(x)
    :=
    \begin{cases}
      f(\delta), & x\in[0,\delta),\\
      f(x),      & x\in[\delta,t],\\
      f(t),      & x\in (t, 1].
    \end{cases}
  \end{equation}
  Since $f$ is continuous on $(0,t]$, $f_\delta$ is continuous on
  $[0,1]$. Hence, by Proposition
  \ref{prop:appendix_weighted_Riemann_summation},
  \begin{equation}
    \frac{1}{n}\sum_{i=1}^{\floor{nt}}
    f_\delta\left(\frac{i}{n}\right)\xi_i
    \plimit
    \xi\int_{0}^{t} f_\delta(x)dx
    =
    \xi\left(
      \delta f(\delta)+\int_{\delta}^{t} f(x)dx
    \right).
    \label{eq:appendix_truncated_weighted_Riemann_summation}
  \end{equation}
  On the other hand, since
  $f_\delta(i/n)=f(\delta)$ for
  $1\le i\le\floor{n\delta}$, we have
  \begin{equation}
    \frac{1}{n}\sum_{i=\floor{n\delta}+1}^{\floor{nt}}
    f\left(\frac{i}{n}\right)\xi_i
    =
    \frac{1}{n}\sum_{i=1}^{\floor{nt}}
    f_\delta\left(\frac{i}{n}\right)\xi_i
    -
    f(\delta)\frac{S_{\floor{n\delta}}}{n}.
  \end{equation}
  By \eqref{eq:appendix_sum_conv_in_prob},
  \begin{equation}
    f(\delta)\frac{S_{\floor{n\delta}}}{n}
    \plimit
    \delta f(\delta)\xi.
  \end{equation}
  Therefore, it follows from
  \eqref{eq:appendix_truncated_weighted_Riemann_summation} that
  \begin{equation}
    \frac{1}{n}\sum_{i=\floor{n\delta}+1}^{\floor{nt}}
    f\left(\frac{i}{n}\right)\xi_i
    \plimit
    \xi\int_\delta^{t} f(x)dx.
    \label{eq:appendix_truncated_sum_convergence}
  \end{equation}

  It remains to control the behavior near the origin. Since $h$ is
  non-increasing, for every $i\ge 1$,
  \begin{equation}
    h\left(\frac{i}{n}\right)
    \le
    n\int_{(i-1)/n}^{i/n}h(x)dx.
  \end{equation}
  Consequently,
  \begin{align}
    \left|
      \frac{1}{n}\sum_{i=1}^{\floor{n\delta}}
      f\left(\frac{i}{n}\right)\xi_i
    \right|
    &\le
    \frac{M}{n}\sum_{i=1}^{\floor{n\delta}}
    h\left(\frac{i}{n}\right)\\
    &\le
    M\int_0^{\floor{n\delta}/n}h(x)\,dx\\
    &\le
    M\int_0^\delta h(x)\,dx.
    \label{eq:appendix_origin_sum_bound}
  \end{align}
  Moreover, \eqref{eq:appendix_uniformly_bounded} and
  \begin{equation}
    \frac{1}{n}\sum_{i=1}^n\xi_i\plimit\xi
  \end{equation}
  imply that $ |\xi|\le M$ almost surely. Hence,
  \begin{equation}
    \left|
      \xi\int_0^\delta f(x)dx
    \right|
    \le
    M\int_0^\delta h(x)dx
    \quad\text{almost surely}.
    \label{eq:appendix_origin_integral_bound}
  \end{equation}
  Combining
  \eqref{eq:appendix_truncated_sum_convergence},
  \eqref{eq:appendix_origin_sum_bound}, and
  \eqref{eq:appendix_origin_integral_bound}, we obtain
  \begin{align}
    \left|
      \frac{1}{n}\sum_{i=1}^{\floor{nt}}
      f\left(\frac{i}{n}\right)\xi_i
      -
      \xi\int_{0}^{t} f(x)dx
    \right|
    &\le
    \left|
      \frac{1}{n}\sum_{i=\floor{n\delta}+1}^{\floor{nt}}
      f\left(\frac{i}{n}\right)\xi_i
      -
      \xi\int_\delta^{t} f(x)dx
    \right|\\
    &\quad+
    2M\int_0^\delta h(x)dx.
    \label{eq:appendix_unbounded_function_error}
  \end{align}

  Let $\varepsilon>0$. Since $h$ is integrable, we can choose
  $\delta\in(0,t)$ such that
  \begin{equation}
    2M\int_0^\delta h(x)dx<\frac{\varepsilon}{2}.
  \end{equation}
  Then, it follows from
  \eqref{eq:appendix_truncated_sum_convergence} and
  \eqref{eq:appendix_unbounded_function_error} that
  \begin{align}
    \limsup_{n\to\infty}
    P\left(
      \left|
        \frac{1}{n}\sum_{i=1}^{\floor{nt}}
        f\left(\frac{i}{n}\right)\xi_i
        -
        \xi\int_{0}^{t} f(x)dx
      \right|>\varepsilon
    \right)
    &=0,
  \end{align}
  which completes the proof.
\end{proof}

\section{Remaining proofs of Corollary \ref{cor:amnesic_dynamic_ERW}}
\label{sec:appendix_complete_proof_amnesic_dynamic_ERW}
In this section, we prove Lemmas \ref{lemma:ADERW_Infinitesimality}, \ref{lemma:ADERW_WLLN_QuadraticVariation}, \ref{lemma:amnesic_dynamic_ERW_Mean-square_approximation} and \ref{lemma:amnesic_dynamic_ERW_tightness}, whose proofs were deferred in Section \ref{sec:proof_amnesic_dynamic_ERW}.

Recall that $\delta = \alpha(\beta+1) - \beta$.
Note that
\begin{center}
  $\delta < 1/2$\quad if and only if\quad $\displaystyle \alpha \in \left(-1, \frac{2\beta+1}{2(\beta+1)}\right)$.
\end{center}
By \eqref{eq:Gamma_function_asymptotics},
\begin{equation}
  \lim_{n\to \infty} n^{-\beta}\mu_{n} = \frac{1}{\Gamma(\beta+1)}.\label{eq:amnesic_dynamic_ERW_mu_n_asymptotics}
\end{equation}

We first prove Lemma \ref{lemma:ADERW_WLLN_QuadraticVariation}.
By \eqref{eq:ERW_step_conditional_expectation},
\begin{equation}
  E[X_{n+1} \mid \mathcal{F}_{n}] = \frac{(\beta+1)\alpha_{n}}{n\mu_{n+1}} \sum_{k=1}^{n} X_{k}\mu_{k} + (1-\alpha_{n})\varepsilon_{n}.
\end{equation}
Put
\begin{equation}
  Y_{n} := \sum_{k=1}^{n} X_{k}\mu_{k}.
\end{equation}
Then, we obtain
\begin{equation}
  E[Y_{n+1} \mid \mathcal{F}_{n}] = \left(1 + \frac{(\beta+1)\alpha_{n}}{n}\right)Y_{n} + \mu_{n+1}(1-\alpha_{n})\varepsilon_{n},
\end{equation}
so taking the expectation and solving the recursion, we have
\begin{equation}
  E[Y_{n}]
  =
  B_{n, j} E[Y_{j}] 
  +
  \sum_{k=j}^{n-1} \mu_{k+1} (1 - \alpha_{k})\varepsilon_{k}B_{n, k+1}
  \label{eq:amnesic_dynamic_ERW_Y_n}
\end{equation}
for $\beta+1 < j \le n$, where
\begin{equation}
  B_{n, k} := \prod_{\ell=k}^{n-1} \left(1 + \frac{(\beta+1)\alpha_{\ell}}{\ell}\right).
\end{equation}
Note that $B_{n, k}$ may be negative when $ k < \beta + 1$ since a factor in $B_{n, k}$ may be negative.
\begin{lemma}
  \label{lemma:amnesic_dynamic_ERW_WLLN_for_Y_n}
  We have the following results.
  \begin{enumerate}[label = (\roman*), ref=\roman*]
    \item \label{lemma:amnesic_dynamic_ERW_WLLN_b_n_regularly_varying}For each integer $j > \beta+1$, the sequence $\{B_{n, j}\}_{n\ge 1}$ varies regularly with index $(\beta+1)\alpha$, i.e., $B_{\floor{nt}, j}/B_{n, j} \to t^{(\beta+1)\alpha}$ as $n$ tends to infinity for all $t\in (0, \infty)$.
    \item \label{lemma:amnesic_dynamic_ERW_WLLN_Y_n_expectation_asymptotics}It holds that $\displaystyle E[Y_n] = \frac{\varepsilon}{\beta+1} n\mu_{n+1} + o(n\mu_{n+1})$ as $n\to \infty$.
    \item \label{lemma:amnesic_dynamic_ERW_WLLN_L^2_LLN}It holds that $\displaystyle \frac{E[(Y_n - E[Y_n])^2 ] }{(n\mu_{n})^{2}}\to 0$ as $n\to \infty$.
  \end{enumerate}
\end{lemma}
\begin{proof}
  Throughout the proof, fix $j > \beta+1$.
  Then, we have $B_{n, k} = B_{n, j} / B_{k, j}$, so we omit the second subscript of $B_{n, j}$ whenever it is $j$, and simply write $B_{n}$.

  \eqref{lemma:amnesic_dynamic_ERW_WLLN_b_n_regularly_varying}
  By Taylor's theorem, for $x > -1$, there exists a positive number $\theta_{x}\in (0, 1)$ such that
\begin{equation}
  \log (1+x) = x - \frac{x^2}{2(1+\theta_{x} x)^2}.\label{eq:ADERW_LogTaylor}
\end{equation}
For $t > 1$, there exists a positive number $\theta_{k} \in (0,1)$ such that
\begin{align}
  \log \frac{B_{\floor{nt}}}{B_{n}}
  &=
  \sum_{k=n}^{\floor{nt}-1} \log \left(1+\frac{(\beta+1)\alpha_{k}}{k}\right)\\
  &=
  (\beta+1)\alpha\sum_{k=n}^{\floor{nt} -1} \frac{1}{k}
  + (\beta+1)\sum_{k=n}^{\floor{nt}-1} \frac{\alpha_{k}-\alpha}{k}\\
  &\quad- \frac{1}{2}\sum_{k=n}^{\floor{nt} -1} \frac{(\beta+1)^{2}\alpha_k^2}{(k+\theta_k (\beta+1)\alpha_k)^2}.\label{eq:ADERW_LogBnRatioExpansion}
\end{align}
The first term of the RHS converges to $(\beta+1)\alpha \log t$ as $n\to \infty$.
It is enough to show that the second and third terms of the RHS converge to $0$ as $n\to \infty$.
For the third term,
\begin{equation}
  \left|\sum_{k=n}^{\floor{nt} -1} \frac{(\beta+1)^{2}\alpha_k^2}{2(k+\theta_k (\beta+1)\alpha_k)^2} \right|
  \le
  \sum_{k=n}^{\infty} \frac{2(\beta+1)^{2}}{k^2} \to 0 \quad \text{as $n\to \infty$},
\end{equation}
since $\alpha_k \in (-1, 1)$, and $1 + \theta_{k}(\beta+1)\alpha_{k}/k > 1-(\beta+1)/k \ge 1/2 $ for $k$ sufficiently large.
For the second term, letting
\begin{equation}
  T_{n} := \sum_{k=1}^{n-1} (\alpha_{k} -\alpha),\label{eq:ADERW_TnCesaroSum}
\end{equation}
we have
\begin{equation}
  \sum_{k=n}^{\floor{nt} - 1} \frac{\alpha_{k} - \alpha}{k} = \frac{T_{\floor{nt}}}{\floor{nt}} - \frac{T_{n}}{n} + \sum_{k=n}^{\floor{nt}-1} \frac{T_{k+1}}{k(k+1)}\to 0\quad \text{as $n\to\infty$}
\end{equation}
by Abel's summation formula and \eqref{eq:amnesic_dynamic_ERW_Cesaro_sum}.
For $t\le 1$, the same argument as above applies to $\displaystyle \log \frac{B_{n}}{B_{\floor{nt}}}$, which completes the proof.

\eqref{lemma:amnesic_dynamic_ERW_WLLN_Y_n_expectation_asymptotics}
By \eqref{eq:amnesic_dynamic_ERW_Y_n},
\begin{equation}
  \frac{E[Y_n]}{n\mu_{n+1}}
  =
  \frac{B_{n} E[Y_{j}]}{n\mu_{n+1}}
  +
  \frac{B_{n}}{n\mu_{n+1}}\left(\sum_{k=j}^{n-1} \frac{\mu_{k+1}(1-\alpha_{k})}{B_{k+1}}\right)
  \cdot \frac{\sum_{k=j}^{n-1} \frac{\mu_{k+1}(1-\alpha_{k})\varepsilon_{k}}{B_{k+1}}}{\sum_{k=j}^{n-1} \frac{\mu_{k+1}(1-\alpha_{k})}{B_{k+1}}}.
\end{equation}
The first term converges to zero by \eqref{lemma:amnesic_dynamic_ERW_WLLN_b_n_regularly_varying} and \eqref{eq:amnesic_dynamic_ERW_mu_n_asymptotics}.
By definition of $\mu_{n}$ and $B_{n}$,
\begin{equation}
  \frac{(k+1)\mu_{k+2}}{B_{k+1}}
  -
  \frac{k\mu_{k+1}}{B_{k}}
  =
  (\beta+1) \cdot \frac{\mu_{k+1}(1-\alpha_{k})}{B_{k+1}},
\end{equation}
and so, by telescoping,
\begin{equation}
  \sum_{k=j}^{n-1} \frac{\mu_{k+1}(1-\alpha_{k})}{B_{k+1}} = \frac{n\mu_{n+1}}{B_{n}(\beta+1)} - \frac{j\mu_{j + 1}}{\beta+1}.
\end{equation}
It follows from \eqref{lemma:amnesic_dynamic_ERW_WLLN_b_n_regularly_varying} that $n\mu_{n+1}/B_{n} \to \infty$, and hence
\begin{equation}
  \lim_{n\to \infty}
  \frac{\sum_{k=j}^{n-1} \frac{\mu_{k+1}(1-\alpha_{k})\varepsilon_{k}}{B_{k+1}}}{\sum_{k=j}^{n-1} \frac{\mu_{k+1}(1-\alpha_{k})}{B_{k+1}}}
  =
  \varepsilon
\end{equation}
since $\varepsilon_{n} \to \varepsilon$ as $n\to \infty$. This completes the proof.

\eqref{lemma:amnesic_dynamic_ERW_WLLN_L^2_LLN}
Put $Z_{n} := Y_n - E[Y_{n}] $ for each $n\ge j$.
Since
\begin{equation}
  E[Z_{n+1} \mid \mathcal{F}_{n}] = \left(1 + \frac{(\beta+1)\alpha_{n}}{n}\right)Z_{n},
\end{equation}
letting
\begin{equation}
  M_{j} := Z_{j}, \quad \text{and}\quad M_{n} := \frac{Z_{n}}{B_{n}},
\end{equation}
we find that $\{M_{n}\colon n\ge j\}$ is a square-integrable martingale.
Noting that
\begin{equation}
  M_{n} - M_{n-1} = \frac{\mu_{n}}{B_{n}}d_n,
\end{equation}
we have
\begin{equation}
  E[Z_n^2]
  =
  B_{n}^{2} E[Z_{j}^{2}]
  +
  B_{n}^{2} \sum_{k=j + 1}^{n} \frac{\mu_{k}^{2}}{B_{k}^{2}} E[d_{k}^{2}].
\end{equation}
It follows from \eqref{lemma:amnesic_dynamic_ERW_WLLN_b_n_regularly_varying} and \eqref{eq:amnesic_dynamic_ERW_mu_n_asymptotics} that $\{B_{n}^{2}\}$, $\{\sum_{k=j + 1}^{n} \mu_{k}^{2}/B_{k}^{2}\}$ and $\{ (n\mu_{n})^{2} \}$ are regularly varying with index  $2(\beta+1)\alpha$, $2\beta-2(\beta+1)\alpha + 1$ and $2(\beta+1)$, respectively.
Therefore, since $E[d_{k}^2]\le 4$, we obtain
\begin{equation}
  \frac{E[Z_n^2]}{(n\mu_{n})^2} \to 0 \quad \text{as $n\to \infty$,}
\end{equation}
which completes the proof.
\end{proof}
We now prove Lemma \ref{lemma:ADERW_WLLN_QuadraticVariation}.
\begin{proof}[Proof of Lemma \ref{lemma:ADERW_WLLN_QuadraticVariation}]
  By Lemma \ref{lemma:amnesic_dynamic_ERW_WLLN_for_Y_n} \eqref{lemma:amnesic_dynamic_ERW_WLLN_Y_n_expectation_asymptotics} and \eqref{lemma:amnesic_dynamic_ERW_WLLN_L^2_LLN},
  \begin{equation}
    E\left[\left| \frac{Y_{n}}{n\mu_{n+1}} - \frac{\varepsilon}{\beta+1} \right|^{2}\right]
    \to
    0 \quad \text{as $n\to \infty$.}
  \end{equation}

  Noting that
  \begin{equation}
    E[X_{n+1} \mid \mathcal{F}_{n}] - \varepsilon
    =
    (\beta+1)\alpha_{n}\left(\frac{Y_{n}}{n\mu_{n+1}} - \frac{\varepsilon}{\beta+1}\right)
    +
    (1-\alpha_{n})(\varepsilon_{n} - \varepsilon),
  \end{equation}
  we obtain, by the Minkowski inequality,
  \begin{equation}
    E\left[ |E[X_{n+1} \mid \mathcal{F}_{n}] - \varepsilon|^{2} \right]^{1/2}
    \to
    0 \quad \text{as $n\to \infty$,}
  \end{equation}
  and hence it follows from the Cauchy--Schwarz inequality that
  \begin{align}
    &E\left[ \left|E[X_{n+1} \mid \mathcal{F}_{n}]^{2} - \varepsilon^{2}\right| \right]\\
    &\le
    E\left[ |E[X_{n+1} \mid \mathcal{F}_{n}] - \varepsilon|^{2} \right]^{1/2}
    E\left[ |E[X_{n+1} \mid \mathcal{F}_{n}] + \varepsilon|^{2} \right]^{1/2}
    \to 0
  \end{align}
  as $n\to \infty$, which completes the proof.
\end{proof}

We next determine the coefficients $c_{n, j}$.
By \eqref{eq:definition_cnj},
\begin{equation}
  c_{n, j} - 1  = \frac{j+ (\beta+1)\alpha_{j}}{j+\beta}(c_{n, j+1}-1) + \frac{(\beta+1)\alpha_{j}}{j+\beta}.
\end{equation}
Solving this recursion, we have
\begin{equation}
  c_{n, j} = 1 + \sum_{k=j}^{n-1} \frac{(\beta+1)\alpha_{k}}{k+\beta}\prod_{i=j}^{k-1} \frac{i + (\beta+1)\alpha_{i}}{i + \beta}.\label{eq:amnesic_dynamic_ERW_coefficients}
\end{equation}
Here, we set $c_{n, n} = 1$ and $c_{n, j} = 0$ when $j > n$.
We first rewrite the expression of the coefficients.
Put
\begin{equation}
  A_{n, j}
  :=
  \prod_{i=j}^{n-1} \frac{i + (\beta+1)\alpha_{i}}{i + \beta}
\end{equation}
for $1\le j\le n$.
We set $A_{n, j} = 0$ when $j > n$.
Substituting $A_{n, j}$ into \eqref{eq:amnesic_dynamic_ERW_coefficients}, we obtain
\begin{align}
  c_{n, j}
  =
  1 + \sum_{k=j}^{n-1} \frac{(\beta+1)\alpha_{k}}{k+\beta} A_{k, j},\label{eq:amnesic_dynamic_ERW_coefficients2}
\end{align}
and since
\begin{equation}
  \frac{(\beta+1)\alpha_{k}}{k+\beta} A_{k, j}
  =
  A_{k+1, j} - A_{k, j} + \frac{\beta}{k+\beta} A_{k, j},
\end{equation}
we can rewrite the expression \eqref{eq:amnesic_dynamic_ERW_coefficients2} as
\begin{equation}
  c_{n, j}
  =
  1 + A_{n, j} - A_{j, j} + \beta \sum_{k=j}^{n-1} \frac{A_{k, j}}{k+\beta}
  =
  A_{n, j} + \beta \sum_{k=j}^{n-1} \frac{A_{k, j}}{k+\beta}
\label{eq:ADERW_CoefficientsUsingAnj}
\end{equation}
for $1\le j\le n$.
In order to prove the remaining lemmas, we use the following two results.
\begin{lemma}[Potter-type bound]
  \label{lemma:ADERW_AnjPotterBound}
  For all $\varepsilon > 0$, there exist a positive integer $N_{\varepsilon}$ and positive constants $C_{0}, C_{1}$ such that
  \begin{equation}
    C_{1} \left(\frac{n}{j}\right)^{\delta-\varepsilon}
    \le
    A_{n, j}
    \le
    C_{0} \left(\frac{n}{j}\right)^{\delta+\varepsilon}\label{eq:ADERW_AnjPotterBound}
  \end{equation}
  for all $N_{\varepsilon} < j \le n$.
\end{lemma}
\begin{lemma}[Uniform convergence theorem]
  \label{lemma:ADERW_UCT}
  For all $\eta \in (0, 1)$,
  \begin{equation}
    \sup_{t\in [\eta, 1]}
    \left|A_{n, \floor{nt}} - t^{-\delta} \right| \to 0 \quad \text{as $n\to \infty$.}
  \end{equation}
\end{lemma}
Although these lemmas follow from the general theory of regularly varying functions, specifically from the uniform convergence theorem for regularly varying functions \cite[Theorem 1.5.2]{BinghamGoldieTeugels87RegularVariation} and Potter's Theorem \cite[Theorem 1.5.6]{BinghamGoldieTeugels87RegularVariation}, we present an elementary proof.
We provide the proofs of them together.
\begin{proof}[Proofs of Lemmas \ref{lemma:ADERW_AnjPotterBound} and \ref{lemma:ADERW_UCT}]
  Let $\delta_{k} = (\beta+1)\alpha_{k} - \beta$.
  By \eqref{eq:amnesic_dynamic_ERW_Cesaro_sum}, there exists a positive integer $N_{\varepsilon}$ such that $N_{\varepsilon} > \beta + 1$ and
  \begin{equation}
    \frac{|T_{n}|}{n+\beta} \le \varepsilon \quad \text{for all $n > N_{\varepsilon}$,}
  \end{equation}
  where $T_{n}$ is defined by \eqref{eq:ADERW_TnCesaroSum}.
  By the same calculation as that used to obtain \eqref{eq:ADERW_LogBnRatioExpansion},
  \begin{equation}
    \log A_{n, j}
    =
    \delta \sum_{k=j}^{n-1} \frac{1}{k+\beta}
    +
    \sum_{k=j}^{n-1} \frac{\delta_{k} - \delta}{k+\beta}
    - \frac{1}{2}\sum_{k=j}^{n-1} \frac{\delta_{k}^{2}}{(k+\beta+\theta_{k}\delta_{k})^{2}}
  \end{equation}
  for all $N_{\varepsilon} < j \le n$.
  The third term is $O(j^{-1})$ since $|\delta_{k}| \le 2\beta + 1$ and $\displaystyle 1 + \frac{\beta + \theta_{k}\delta_{k}}{k} > \frac{1}{2}$ for $k$ sufficiently large.
  For the second term, by Abel's summation formula and the triangle inequality,
  \begin{align}
    \left| \sum_{k=j}^{n-1} \frac{\delta_{k} - \delta}{k+\beta} \right|
    &\le
    \frac{|T_{n}|}{n+\beta}
    +
    \frac{|T_{j}|}{j+\beta}
    +
    \sum_{k=j}^{n-1} \frac{|T_{k+1}|}{(k+\beta)(k+\beta+1)}\\
    &\le 2\varepsilon + \varepsilon \log \frac{n}{j},
  \end{align}
  and hence there exists a positive constant $C_{\varepsilon}$ such that
  \begin{equation}
    \left|\log A_{n, j} - \delta \log \frac{n}{j}\right|
    \le
    C_{\varepsilon}
    +
    \varepsilon \log \frac{n}{j}.
  \end{equation}
  Since the function $x\mapsto \exp(x)$ is increasing, we obtain \eqref{eq:ADERW_AnjPotterBound}.

  On the other hand, for $\eta \in (0, 1)$,
  \begin{equation}
    \sup_{\eta n\le j\le n}
    \left|\sum_{k=j}^{n-1} \frac{\delta_{k} - \delta}{k+\beta}\right|
    \to 0 \quad \text{as $n\to \infty$,}
  \end{equation}
  and hence we have
  \begin{equation}
    \sup_{\eta n\le j\le n}
    \left|\log A_{n, j} - \delta \log\frac{n}{j}\right|
    \to 0 \quad \text{as $n\to \infty$,}
  \end{equation}
  which proves Lemma \ref{lemma:ADERW_UCT}.
\end{proof}

We show the infinitesimality condition.
\begin{proof}[Proof of Lemma \ref{lemma:ADERW_Infinitesimality}]
  Fix any $\max\{0, \delta\} < \rho < 1/2$.
  By Lemma \ref{lemma:ADERW_AnjPotterBound}, there exist a positive constant $C_{0}$ sufficiently large such that
  \begin{equation}
    |A_{n, j}| \le C_{0} \left(\frac{n}{j}\right)^{\rho}
  \end{equation}
  for $1 \le j \le n$, and hence we have, by the triangle inequality,
  \begin{align}
    |c_{m, j} |
    &\le
    |A_{m, j} |
    +
    \beta \sum_{k=j}^{m-1} \frac{|A_{k, j}|}{k+\beta}
    \le
    C_{0} \left(\frac{m}{j}\right)^{\rho}
    +
    \beta C_{0} j^{-\rho}\sum_{k=j}^{m-1} \frac{k^{\rho}}{k+\beta}\\
    &\le
    C_{0} \left(\frac{m}{j}\right)^{\rho}
    +
    \beta C_{0} j^{-\rho}\sum_{k=j}^{m-1} k^{\rho-1}
    \le
    C_{0}\left(1 + \frac{\beta}{\rho}\right)\left(\frac{m}{j}\right)^{\rho}.\label{eq:ADERW_cmjBound}
  \end{align}
  Therefore, it holds that
  \begin{equation}
    \max_{1\le m\le n} \max_{1\le j\le m} |c_{m, j} |
    =
    O(n^{\rho}) \quad \text{as $n\to \infty$,}
  \end{equation}
  which implies Lemma \ref{lemma:ADERW_Infinitesimality}.
\end{proof}

\begin{proof}[Proof of Lemma \ref{lemma:amnesic_dynamic_ERW_Mean-square_approximation}]
  For $t=0$, the assertion is obvious, so we suppose that $t > 0$.
  
  Fix $\eta \in (0, t)$.
  We first consider the case where $j/n \ge \eta$.
  By Lemma \ref{lemma:ADERW_UCT},
  \begin{equation}
    e_{n}
    :=
    \sup_{\floor{n\eta} < j\le n}
    \left|A_{n, j} - \left(\frac{j}{n}\right)^{-\delta} \right|
    \to 0 \quad \text{as $n\to \infty$,}\label{eq:ADERW_UCTError}
  \end{equation}
  and so it follows that, for sufficiently large $n$, and for all $n\eta \le j\le n$,
  \begin{equation}
    m_{\eta}
    :=
    \frac{1}{2}\min_{t\in [\eta, 1]} t^{-\delta}
    \le
    A_{n, j}
    \le
    2\max_{t\in [\eta, 1]} t^{-\delta}
    =:
    M_{\eta}.\label{eq:amnesic_dynamic_ERW_a_n_ratio_bound}
  \end{equation}
  Noting that $A_{n, j} = A_{n, k} A_{k, j}$ for all $\floor{n\eta} < j \le k \le n$, we obtain, by \eqref{eq:ab-cd_a_b-d_plus_d_a-c},
  \begin{align}
    \left|A_{k, j} - \left(\frac{j}{k}\right)^{-\delta}\right|
    &=
    \left|\frac{A_{n, j}}{A_{n, k}} - \frac{(j/n)^{-\delta}}{(k/n)^{-\delta}}\right|\\
    &\le
    \frac{|A_{n,j} - (j/n)^{-\delta} |}{|A_{n,k}|}
    +
    \left(\frac{j}{n}\right)^{-\delta}
    \cdot
    \left|\frac{A_{n, k} - (k/n)^{-\delta}}{A_{n, k}(k/n)^{-\delta}}\right|\\
    &\le
    \frac{e_{n}}{m_{\eta}}
    +
    \frac{M_{\eta} e_{n}}{m_{\eta}^{2}}
    =
    \left(\frac{1}{m_{\eta}} + \frac{M_{\eta}}{m_{\eta}^{2}}\right) e_{n}.
  \end{align}
  Thus, for all $\floor{n\eta} < j\le k \le \floor{nt}$,
  \begin{align}
    \left| c_{\floor{nt}, j} - \left(\frac{\floor{nt}}{j}\right)^{\delta} - \beta \sum_{k=j}^{\floor{nt}-1}\frac{(j/k)^{-\delta}}{k+\beta}\right|
    &\le
    e_{n}
    +\beta \left(\frac{1}{m_{\eta}} + \frac{M_{\eta}}{m_{\eta}^{2}}\right) e_{n}
    \sum_{k=j}^{n-1} \frac{1}{k+\beta}\\
    &\le
    e_{n}
    +
    \beta \log \frac{1}{\eta} \left(\frac{1}{m_{\eta}} + \frac{M_{\eta}}{m_{\eta}^{2}}\right) e_{n},
  \end{align}
  which implies
  \begin{equation}
    \sup_{\floor{n\eta} < j \le \floor{nt}}
    \left| c_{\floor{nt}, j} - \left(\frac{\floor{nt}}{j}\right)^{\delta} - \beta \sum_{k=j}^{\floor{nt}-1} \frac{(j/k)^{-\delta}}{k+\beta}\right|
    \to 0 \quad \text{as $n\to \infty$}.
  \end{equation}
  Moreover, noting that
  \begin{equation}
    \sum_{k=j}^{\floor{nt}-1} \frac{(j/k)^{-\delta}}{k+\beta}
    =
    \left(\frac{j}{n}\right)^{-\delta}
    \frac{1}{n}\sum_{k=j}^{\floor{nt}-1} \left(\frac{k}{n}\right)^{\delta-1}\frac{k}{k+\beta},
  \end{equation}
  we obtain the uniform convergence of Riemann sum:
  \begin{equation}
    \sup_{\floor{n\eta} < j \le \floor{nt}}
    \left|
      \sum_{k=j}^{\floor{nt}-1}\frac{(j/k)^{-\delta}}{k+\beta}
      -
      \left(\frac{j}{n}\right)^{-\delta} \int_{j/n}^{t} u^{\delta-1}du
    \right|
    \to 0 \quad \text{as $n\to \infty$.}
  \end{equation}
  Hence, it follows that
  \begin{equation}
    \sup_{\floor{n\eta} < j \le \floor{nt}}
    \left| c_{\floor{nt}, j} - K\left(t, \frac{j}{n}\right)\right|
    \to 0 \quad \text{as $n\to \infty$}.\label{eq:ADERW_M-SApproxDistantOrigin}
  \end{equation}
  
  On the other hand, by \eqref{eq:ADERW_cmjBound} and Lemma \ref{lemma:ADERW_AnjPotterBound},
  \begin{align}
    \left| c_{\floor{nt}, j} - K\left(t, \frac{j}{n}\right)\right|^{2}
    &\le
    C_{0} \left(\frac{n}{j}\right)^{2\rho}
  \end{align}
  for some $C_{0} > 0$, any $\max\{0, \delta\} < \rho < 1/2$, and all $1\le j\le \floor{n\eta}$, and so
  \begin{equation}
    \limsup_{n\to \infty}
    \frac{1}{n}\sum_{j=1}^{\floor{n \eta}} \left| c_{\floor{nt}, j} - K\left(t, \frac{j}{n}\right)\right|^{2}
    \le C_{1} \eta^{1-2\rho}\label{eq:ADERW_M-SApproxNearOrigin}
  \end{equation}
  for some $C_{1} > 0$.
  Therefore, by \eqref{eq:ADERW_M-SApproxDistantOrigin} and \eqref{eq:ADERW_M-SApproxNearOrigin},
  \begin{equation}
    \limsup_{n\to \infty}
    \frac{1}{n}\sum_{j=1}^{n} \left| c_{\floor{nt}, j} - K\left(t, \frac{j}{n}\right)\right|^{2}
    \le
    C_{1} \eta^{1-2\rho},
  \end{equation}
  which implies Lemma \ref{lemma:amnesic_dynamic_ERW_Mean-square_approximation} since $\eta \in (0, t)$ is arbitrary. 
\end{proof}

We finally prove the tightness condition.
\begin{proof}[Proof of Lemma \ref{lemma:amnesic_dynamic_ERW_tightness}]
  Without loss of generality, we can assume $s\le t$.
  Put $h := \floor{nt} - \floor{ns}$.
  The assertion is obvious when $h=0$, so we suppose $h \ge 1$.
  Since $c_{n, j} = 0$ when $j > n$, we have
  \begin{equation}
    \sum_{j=1}^{n} (c_{\floor{nt}, j} - c_{\floor{ns}, j})^{2}
    =
    \sum_{j=1}^{\floor{ns}} (c_{\floor{nt}, j} - c_{\floor{ns}, j})^{2}
    +
    \sum_{j=\floor{ns} + 1}^{\floor{nt}} (c_{\floor{nt}, j})^{2}.
  \end{equation}
  Fix $\max\{0, \delta\} < \rho < 1/2$.
  By \eqref{eq:amnesic_dynamic_ERW_coefficients2} and Lemma \ref{lemma:ADERW_AnjPotterBound},
  \begin{equation}
    |c_{\floor{nt}, j} - c_{\floor{ns}, j}|
    =
    \left|\sum_{k=\floor{ns}}^{\floor{nt}-1}
    \frac{(\beta+1)\alpha_{k}}{k+\beta} A_{k, j}\right|
    \le
    (\beta+1)C_{0}j^{-\rho} \sum_{k=\floor{ns}}^{\floor{nt}-1} k^{\rho-1}
  \end{equation}
  for some $C_{0} > 0$,
  and hence we obtain, by the Cauchy--Schwarz inequality,
  \begin{align}
    \sum_{j=1}^{\floor{ns}} (c_{\floor{nt}, j} - c_{\floor{ns}, j})^{2}
    &\le
    (\beta+1)^{2}C_{0}^{2} \sum_{j=1}^{\floor{ns}} j^{-2\rho}
    \left( \sum_{k=\floor{ns}}^{\floor{nt} -1 } k^{\rho-1} \right)^{2}\\
    &\le \frac{(\beta+1)^{2}C_{0}^{2}}{1-2\rho} \floor{ns}^{1-2\rho}
    \cdot h \sum_{k=\floor{ns}}^{\floor{nt} -1 } k^{2\rho-2}\\
    &\le C_{1} h \floor{ns}^{1-2\rho}
    \left( \floor{ns}^{2\rho-2} + \int_{\floor{ns}}^{\infty} x^{2\rho-2}dx\right)\\
    &= C_{1} h \floor{ns}^{1-2\rho}
    \left( \frac{1}{\floor{ns}} + \frac{1}{1-2\rho}\right) \floor{ns}^{2\rho-1}\\
    &\le C_{1}\left(1 + \frac{1}{1-2\rho}\right) h,
  \end{align}
  where $\displaystyle C_{1} := \frac{(\beta+1)^{2}C_{0}^{2}}{1-2\rho}.$
  For the second term, by \eqref{eq:ADERW_cmjBound},
  \begin{align}
    \sum_{j=\floor{ns}+1}^{\floor{nt}} (c_{\floor{nt}, j})^{2}
    &\le
    C_{0}^{2}\left(1+ \frac{\beta}{\rho}\right)^{2}
    \floor{nt}^{2\rho}\sum_{j=\floor{ns}+1}^{\floor{nt}} j^{-2\rho}\\
    &\le
    C_{0}^{2} \left(1+ \frac{\beta}{\rho}\right)^{2}
    \floor{nt}^{2\rho} \int_{\floor{ns}}^{\floor{nt}} x^{-2\rho} dx\\
    &\le
    C_{2}
    \floor{nt} \left(1 - \left(\frac{\floor{ns}}{\floor{nt}}\right)^{1-2\rho}\right)\\
    &\le
    C_{2}
    \floor{nt} \left(1 - \frac{\floor{ns}}{\floor{nt}}\right)
    =
    C_{2} h,
  \end{align}
  where $\displaystyle C_{2} := \frac{C_{0}^{2}}{1-2\rho} \left(1+ \frac{\beta}{\rho}\right)^{2}$.
  Therefore, letting
  \begin{equation}
    A := C_{1}\left(1 + \frac{1}{1-2\rho}\right) + C_{2},
  \end{equation}
  we obtain
  \begin{equation}
    \frac{1}{n} \sum_{j=1}^{n} (c_{\floor{nt}, j} - c_{\floor{ns}, j})^{2}
    \le A
    \left| \frac{\floor{nt} - \floor{ns}}{n} \right|,
  \end{equation}
  which completes the proof.
\end{proof}

\section*{Statement on {AI} use}
The author used GPT-6 Sol (OpenAI) for language editing, reviewing mathematical proofs, and discussing mathematical arguments.
The AI-generated suggestions were critically evaluated by the author.
All mathematical arguments and proofs were developed and independently verified by the author, who takes full responsibility for the contents of this paper.

\end{document}